\documentclass[11pt,reqno]{amsart}
\usepackage[T1]{fontenc}
\usepackage{amssymb,mathtools}
\usepackage{lmodern,microtype}
\usepackage[margin=1.12in]{geometry}
\usepackage{xcolor}
\usepackage[colorlinks=true,allcolors=blue]{hyperref}
\hypersetup{
  pdftitle={The Downarowicz--Newhouse bound for symbolic extension entropy},
  pdfauthor={Dingxuan Tang and Zhiming Li},
  pdfkeywords={symbolic extension, entropy structure, Bowen ball, Lyapunov exponent}
}

\newtheorem{theorem}{Theorem}[section]
\newtheorem{proposition}[theorem]{Proposition}
\newtheorem{corollary}[theorem]{Corollary}
\newtheorem{lemma}[theorem]{Lemma}
\numberwithin{equation}{section}
\newcommand{\R}{\mathbb R}
\newcommand{\hnew}{h^{\mathrm{New}}}
\newcommand{\htop}{h_{\mathrm{top}}}
\newcommand{\hsex}{h_{\mathrm{sex}}}
\newcommand{\Diam}{\operatorname{diam}}
\newcommand{\Jac}{\operatorname{Jac}}
\newcommand{\inv}{\mathcal M}
\newcommand{\vol}{\operatorname{vol}}
\allowdisplaybreaks[1]

\title[Symbolic extension entropy of smooth maps]{The Downarowicz--Newhouse bound for symbolic extension entropy}
\author{Dingxuan Tang}
\address{College of Science, Northwest A\&F University, Yangling, Shaanxi 712100, China}
\email{usagi.tang@gmail.com}
\author{Zhiming Li}
\address{School of Mathematics, Northwest University, Xi'an 710127, China}
\email{china-lizhiming@163.com}
\date{}

\begin{document}
\begin{abstract}
Let \(f\) be a \(C^r\) self-map of a compact \(d\)-dimensional Riemannian
manifold, possibly with smooth boundary, where \(1<r<\infty\).
Let \(R(f)\) denote the exponential growth rate of
\(\max\{1,\sup_x\|D_xf^n\|\}\). We prove
\(\hsex(f)\le\htop(f)+dR(f)/(r-1)\le rdR(f)/(r-1)\),
establishing the Downarowicz--Newhouse bound.
More precisely, we construct a symbolic extension for which the maximum
entropy among the invariant lifts of each invariant probability measure
\(\mu\) is \(h_\mu(f)+\Lambda_f(\mu)/(r-1)\).
Here \(\Lambda_f(\mu)\) is the integral of the sum of the positive
Lyapunov exponents, counted with multiplicity.
We prove Burguet's conjecture on Newhouse local entropy and deduce
the pointwise tail entropy bound \(U_f(\mu)\le\Lambda_f(\mu)/r\).
We also prove his conjecture on the transfinite sequence \((u_\alpha)\)
of entropy accumulation. In particular,
\(u_n(\mu)\le(1-r^{-n})\Lambda_f(\mu)/(r-1)\) for every integer \(n\ge1\).
The local entropy estimate follows from polynomial approximation on orbit segments of logarithmic length
and a covering estimate for polynomial images under singular value
constraints.
\end{abstract}
\maketitle

\section{Introduction}

How much extra entropy is needed to code the orbits of a smooth map
over a finite alphabet?  To make this question precise, let \(f:M\to M\) be a continuous map of a compact metric space.
A \emph{symbolic extension} of \(f\) is a continuous surjection
\(\pi:\Sigma\to M\) with \(\pi\circ\sigma=f\circ\pi\), where \(\sigma\)
is the left shift on \(A^{\mathbb Z}\) for a finite alphabet \(A\) and
\(\Sigma\subset A^{\mathbb Z}\) is closed with \(\sigma(\Sigma)\subset\Sigma\). The \emph{symbolic extension entropy}
of \(f\) is $\hsex(f)=\inf_\pi\htop(\sigma|_\Sigma),$
where the infimum runs over all symbolic extensions, with
\(\inf\varnothing=+\infty\). Since entropy cannot increase under a
factor map, $h_{\mathrm{sex}}(f)\ge h_{\mathrm{top}}(f)$.

The answer depends on the regularity of the map.
For $C^\infty$ diffeomorphisms of compact Riemannian manifolds, Boyle, Fiebig and Fiebig~\cite[Theorem~7.8]{BFF} proved that
\(\hsex(f)=\htop(f)\). For each positive integer \(r\), Boyle and
Downarowicz~\cite[Section~5]{BDExamples} constructed \(C^r\) examples
with \(\hsex(f)>\htop(f)\). When the map is $C^1$, even the existence of a symbolic extension can fail. On a closed orientable surface with a
fixed area form, a \(C^1\)-generic area-preserving diffeomorphism is
Anosov or has no symbolic extension, by Downarowicz and
Newhouse~\cite[Theorem~1.3]{DN}.

Downarowicz and Newhouse proposed that the growth of the derivative
should control the additional entropy needed at finite regularity.
For a $C^1$ self-map $f$ of a compact $d$-dimensional Riemannian
manifold $M$, set $R(f)=\lim\limits_{n\to\infty}\frac{1}{n}
         \log^+\!\left(\sup_{x\in M}\|D_x f^n\|\right)$, where $\log^+t=\log\max\{1,t\}$ for $t\ge0.$
Their conjecture~\cite[Conjecture~1.2]{DN} states that, for
$C^r$ maps with $2\le r<\infty$,
\[
   h_{\mathrm{sex}}(f)\le \frac{rd}{r-1}R(f).
\]
We prove this bound in every dimension for the full range
$1<r<\infty$.  The manifold may have smooth boundary, and the map need
not be invertible or even surjective.  More precisely, we construct a single
symbolic extension in which the difference between the entropy of each
invariant measure and the maximal entropy of its lifts is determined
by its positive Lyapunov exponents.
\subsection*{Symbolic extensions and Lyapunov exponents}

For noninteger \(r\) we write \(C^r=C^{\lfloor r\rfloor,r-\lfloor r\rfloor}\).
For integer \(r\) we require continuous derivatives through order \(r\).
Derivatives in boundary charts are taken up to the boundary. Write \(\inv_f(M)\) for the space of invariant Borel probability measures
with the weak\(^*\) topology. For \(\mu\in\inv_f(M)\), let
\(\chi_1(x)\ge\cdots\ge\chi_d(x)\) be the Lyapunov exponents, counted
with multiplicity. Write
\(\chi_i^+(x)=\max\{\chi_i(x),0\}\).

\begin{theorem}\label{thm:main}
Let \(f:M\to M\) be a \(C^r\) map of a compact \(d\)-dimensional Riemannian
manifold, possibly with smooth boundary, where \(1<r<\infty\).
There is a symbolic extension
\mbox{\(\pi:(\Sigma,\sigma)\to(M,f)\)} such that for every \(\mu\in\inv_f(M)\),
\[
 \max_{\substack{\nu\in\inv_\sigma(\Sigma)\\\pi_*\nu=\mu}}h_\nu(\sigma)
 =h_\mu(f)+\frac{\Lambda_f(\mu)}{r-1},
\]
where $\Lambda_f(\mu):=\int_M\sum_{i=1}^d\chi_i^+(x)\,d\mu(x).$
In particular,
\[
 \hsex(f)\le \htop(f)+\frac{dR(f)}{r-1}\le\frac{rd}{r-1}R(f).
\]
\end{theorem}

Downarowicz and Maass~\cite{DM} proved the existence of symbolic extensions
for \(C^r\) interval and circle maps with \(r>1\). Burguet~\cite{BurInv,Bur}
treated surface maps, and Burguet and Liao~\cite{BL} treated
three-dimensional diffeomorphisms. In arbitrary dimension, Burguet~\cite[Theorem~4]{BurNE} assumed that
every ergodic measure of positive entropy has only nonnegative Lyapunov
exponents. Under this assumption he constructed a symbolic extension for which the maximal entropy of a lift of $\mu$ is
$h_\mu(f)+d\Lambda_f(\mu)/(r-1)$. Theorem~\ref{thm:main} removes this hypothesis and replaces
\(d/(r-1)\) by \(1/(r-1)\).

For $C^{1,\alpha}$ maps on manifolds without boundary,
$0<\alpha\le1$, Luo and Yang~\cite[Theorem~A]{LY} obtained the
formula in Theorem~\ref{thm:main} with \(r=1+\alpha\) and \(0<\alpha\le1\).
For \(r>2\), their theorem with \(\alpha=1\) yields a symbolic
extension for which the maximum entropy among the lifts of \(\mu\)
is \(h_\mu(f)+\Lambda_f(\mu)\).
The higher derivatives allow us to reduce the coefficient of
\(\Lambda_f(\mu)\) from \(1\) to \(1/(r-1)\).

The advantage of the formula for lifts is particularly clear when
only a few directions expand.  If at most $k$ Lyapunov exponents are
positive $\mu$-almost everywhere, then every invariant lift of $\mu$
in this extension has entropy at most $h_\mu(f)+kR(f)/(r-1)$.  A single extension gives
this bound for all invariant measures, even when the number of
expanding directions varies with the measure.  The main difficulty is
to retain this dependence on the positive exponents while exploiting
the full $C^r$ regularity.  For $r>2$, linearization generally leaves
a quadratic error, even for a smooth map.  Higher-order Taylor
polynomials improve the approximation, but we must also control every
intermediate iterate and keep the cost of matching successive orbit
segments summable over scales.  We do so by approximating orbit segments
of logarithmic length and estimating the covering numbers in terms of
the small singular values of the linearized orbit equations.

\subsection*{Local entropy and the accumulation of entropy}
The key to Theorem~\ref{thm:main} is a local estimate
that relates the entropy inside Bowen balls to the variation of $\Lambda_f$ near a given measure. We write \(\hnew_f(M\mid\nu,s)\) for Newhouse local entropy at scale \(s\),
defined by \eqref{eq:new-local} on ergodic measures and extended by
ergodic decomposition in \eqref{eq:harmonic-local}. Throughout the rest of the introduction,
$f$ satisfies the hypotheses of Theorem~\ref{thm:main}.

\begin{theorem}\label{thm:newhouse}
For every \(\mu\in\inv_f(M)\) and every \(\gamma>0\) there are \(s>0\)
and a weak\(^*\) neighborhood \(V\) of \(\mu\) in \(\inv_f(M)\)
such that every \(\nu\in V\) satisfies
\begin{equation}\label{eq:new-bound}
 \hnew_f(M\mid\nu,s)
 \le\frac{\Lambda_f(\mu)-\Lambda_f(\nu)}{r-1}+\gamma .
\end{equation}
\end{theorem}

Burguet~\cite[Conjecture~1, p.~200]{BurInv} conjectured this estimate
for ergodic $\nu$, allowing the left-hand side to be replaced by
$p_\mu^{-1}h_{f^{p_\mu}}^{\mathrm{New}}(M\mid\nu,s)$ for some integer
$p_\mu\ge1$. 
Theorem~\ref{thm:newhouse} takes \(p_\mu=1\) and allows all invariant \(\nu\). In particular, if $\Lambda_f$ is continuous at $\mu$, then for
every $\varepsilon>0$ there is a scale $s>0$ at which the local
entropy is less than $\varepsilon$ for all measures in some
neighborhood of $\mu$.

The same local entropy estimate controls the accumulation of entropy
at small scales. Fix
\(0<\lambda<1\) and a sequence \(s_k\downarrow0\). Let \(K_{s_k}\)
be the Katok entropy at scale \(s_k\) with mass threshold \(\lambda\)
as in \eqref{eq:katok-rate} and \eqref{eq:harmonic-katok}.
The transfinite sequence \((u_\alpha)\) is defined by
\eqref{eq:successor} and \eqref{eq:limit-ordinal} from the defects
\(\tau_k(\nu)=h_\nu(f)-K_{s_k}(\nu)\). The following bounds were conjectured by
Burguet~\cite[Section~1.3, Conjecture~1]{BurInt}.

\begin{theorem}\label{thm:accumulation}
For every such choice of \(\lambda\) and \((s_k)\), every
\(\mu\in\inv_f(M)\) and every ordinal \(\alpha\),
\[
 u_\alpha(\mu)\le\frac{\Lambda_f(\mu)}{r-1}.
\]
For each integer \(n\ge1\),
\[
 u_n(\mu)\le\left(\sum_{j=1}^nr^{-j}\right)\Lambda_f(\mu)
 =\frac{1-r^{-n}}{r-1}\Lambda_f(\mu).
\]
In particular, \(u_1(\mu)\le\Lambda_f(\mu)/r\).
\end{theorem}

The first term $u_1$ is closely related to tail entropy. Buzzi~\cite[Theorem~2.2]{Buzzi} proved that the topological tail entropy
satisfies \(h^*(f)\le dR(f)/r\) in our normalization. To distinguish expansion in different dimensions, we follow
Burguet~\cite[p.~344]{Bur}, for \(0\le e\le d\) put
\[
 R_e(f)=\lim_{n\to\infty}\frac1n\max_{x\in M}
         \log\max_{0\le j\le e}\|\wedge^j D_xf^n\|.
\]
The limit exists by subadditivity. For \(d\ge1\),
\(R(f)=R_1(f)\le\cdots\le R_d(f)\).
Burguet~\cite[p.~348]{Bur} asked whether \(R_d(f)\) could replace
\(dR(f)\) in Buzzi's bound and whether \(\Lambda_f(\mu)\) could
replace \(d\int_M\chi_1^+\,d\mu\) in the corresponding pointwise
bound. The next corollary answers both questions.

\begin{corollary}\label{cor:tail}
For every \(\mu\in\inv_f(M)\),
\[
 U_f(\mu):=\lim_{s\downarrow0}\limsup_{\nu\to\mu}
 \hnew_f(M\mid\nu,s)\le\frac{\Lambda_f(\mu)}r .
\]
Moreover,
\[
 \begin{gathered}
 h^*(f)=\sup_{\mu\in\inv_f(M)}U_f(\mu)
 \le\frac1r\sup_{\mu\in\inv_f(M)}\Lambda_f(\mu)
 =\frac{R_d(f)}r\le\frac{dR(f)}r,\\
 \hsex(f)\le\htop(f)+\frac{R_d(f)}{r-1}.
 \end{gathered}
\]
\end{corollary}
The factor $1/r$ comes from combining~\eqref{eq:new-bound}
with $h_f^{\mathrm{New}}(M\mid\nu,s)\le h_\nu(f)\le\Lambda_f(\nu)$.
This eliminates $\Lambda_f(\nu)$ from the estimate for nearby
measures.
By \eqref{eq:katok-compare}
and \eqref{eq:successor},
\[
 u_1(\mu)=\lim_{k\to\infty}\limsup_{\nu\to\mu}
 \big(h_\nu(f)-K_{s_k}(\nu)\big)\le U_f(\mu).
\]

\subsection*{Sharpness}
Fix an integer \(r\ge2\), interval maps already show that the
coefficients in these estimates are optimal.  Put  \(a_n=\sum_{j=1}^n r^{-j}\).
Burguet~\cite[Theorem~2]{BurInt} constructed
a \(C^r\) map \(f:[0,1]\to[0,1]\) fixing \(0\) such that, for the
Katok sequence in his example, \(u_n(\delta_0)=a_n\log\|f'\|_\infty>0\)
for every \(n\ge1\). Hence Theorem~\ref{thm:accumulation} and
\eqref{eq:elementary} imply
\[
 \log\|f'\|_\infty=\frac{u_n(\delta_0)}{a_n}
 \le\Lambda_f(\delta_0)\le R(f)\le\log\|f'\|_\infty .
\]
Thus \(u_n(\delta_0)=a_n\Lambda_f(\delta_0)\).
Thus equality holds at every finite stage. At the first infinite ordinal \(\omega\), by \eqref{eq:limit-ordinal}
and Theorem~\ref{thm:accumulation},
\[
 \frac{\Lambda_f(\delta_0)}{r-1}
 =\sup_{n\ge1}u_n(\delta_0)
 \le u_\omega(\delta_0)\le\frac{\Lambda_f(\delta_0)}{r-1}.
\]
For the same map, Corollary~\ref{cor:tail} yields
\[
 \frac{R(f)}r=u_1(\delta_0)\le U_f(\delta_0)\le h^*(f)\le\frac{R(f)}r .
\]

To see that the coefficient in Theorem~\ref{thm:newhouse} is sharp,
suppose that \eqref{eq:new-bound} holds for this map at \(\mu=\delta_0\)
with \(c\ge0\) in place of \(1/(r-1)\). For any \(\gamma>0\), take
the corresponding \(s,V\). By \eqref{eq:local-h}, for \(0<t\le s\)
and \(\nu\in V\),
\[
 (1+c)\hnew_f(M\mid\nu,t)
 \le c\Lambda_f(\nu)+\hnew_f(M\mid\nu,s)
 \le c\Lambda_f(\delta_0)+\gamma.
\]
Taking \(\limsup_{\nu\to\delta_0}\) and then letting \(t\downarrow0\)
and \(\gamma\downarrow0\), we obtain
\((1+c)R(f)/r\le cR(f)\). Hence \(c\ge1/(r-1)\).

For each \(\varepsilon>0\), Burguet~\cite{BurInt} constructed a \(C^r\)
interval map \(g\) with \mbox{\(L=\log\|g'\|_\infty\ge\log 2\)}.
Combining his lower bound with Theorem~\ref{thm:main}, we obtain
\[
 \frac{rL}{r-1}-\varepsilon
 \le\hsex(g)\le\htop(g)+\frac{R(g)}{r-1}
 \le\frac{r}{r-1}R(g)\le\frac{rL}{r-1}.
\]
Since \(\varepsilon/L\le\varepsilon/\log 2\), both the coefficient
\(1/(r-1)\) in the bound for \(\hsex(g)-\htop(g)\) and the coefficient
\(r/(r-1)\) in the Downarowicz--Newhouse bound are sharp for \(C^r\)
interval maps. By the variational principle and \(\Lambda_g(\mu)\le R(g)\),
a smaller coefficient of \(\Lambda_g(\mu)\) in Theorem~\ref{thm:main}
would also reduce the coefficient in the bound for \(\hsex(g)-\htop(g)\).

\subsection*{Outline of the proof}
The starting point is the difference between volume growth over a
fixed number of iterates and its asymptotic rate. For a linear map
$A$ between $d$-dimensional inner product spaces and an integer $q\ge1$,
write
\[
   \Phi(A)=\log\max_{0\le j\le d}\|\wedge^j A\|,
   \qquad
   \Lambda_{f,q}(\nu)=\frac1q\int_M\Phi(D_x f^q)\,d\nu(x).
\]
Each $\Lambda_{f,q}$ is continuous and affine, and
$\Lambda_{f,q}(\nu)\to\Lambda_f(\nu)$. Proposition~\ref{prop:local-loss}, asserts that for
each \(\kappa>1/(r-1)\) there is an \(\varepsilon=\varepsilon(q,\kappa)>0\)
such that for all \(\nu\in\inv_f(M)\),
\[
 \hnew_f(M\mid\nu,\varepsilon)
 \le\kappa\big(\Lambda_{f,q}(\nu)-\Lambda_f(\nu)\big)
       +\frac{\kappa d+2}{q}.
\]
With \(\kappa=1/(r-1)+1/q\), this yields
continuous affine functions \(\Psi_q\) and radii \(\varepsilon_q>0\)
such that
\[
 \Psi+\hnew_f(M\mid\cdot,\varepsilon_q)\le\Psi_q,\qquad
 \Psi_q\longrightarrow\Psi:=\frac{\Lambda_f}{r-1}
 \quad\text{pointwise}.
\]
Thus for each \(\mu\) and \(\gamma>0\), the set
\(\{\nu:\Psi_q(\nu)<\Psi(\mu)+\gamma\}\) is the required neighborhood
in Theorem~\ref{thm:newhouse} for all sufficiently large \(q\).

The geometric problem is to bound the number of sets needed to cover
part of a Bowen ball at a finer scale. Put \(g=f^q\). Along an orbit
of length $n$, the difference between the sum of the one-step volume
growth rates and the growth over the entire orbit is
\[
   \Delta_n^g(y)=\sum_{j=0}^{n-1}\Phi(D_{g^j y}g)-\Phi(D_y g^n).
\] By \eqref{eq:mean-defect},
\(\Lambda_{f,q}(\nu)-\Lambda_f(\nu)\) is the limit of
\((qn)^{-1}\int_M\Delta_n^g\,d\nu\). To relate this defect to a covering number, consider the operator
\[
 L_y(\xi_0,\ldots,\xi_n)
  =(\xi_{j+1}-D_{g^jy}g\,\xi_j)_{j=0}^{n-1},
 \qquad \xi_j\in T_{g^jy}M .
\]
Let \(m_{L_y}(t)\) be the number of singular values of \(L_y\)
in \((0,t]\).
In Lemma~\ref{lem:spectrum} we prove the estimate of
Luo and Yang~\cite[Lemma~3.1]{LY}, which in the integral form
\eqref{eq:count-integral} reads
\[
 \int_0^\infty m_{L_y}(e^{-v})\,dv\le nd+\Delta_n^g(y).
\]
The difficulty for \(r>2\) is to use the higher derivatives while
retaining this estimate over all scales.

To use this estimate for the nonlinear dynamics, we refine a cover
from scale $\rho$ to $\rho^{1+\beta}$ and count small singular values
at the threshold $\rho^a$, where $a,\beta>0$ and $a+\beta<r-1$. Following Yomdin~\cite[Section~2]{Yomdin} and
Gromov~\cite[Section~3.3]{Gromov}, we approximate orbit segments by
polynomial maps. For two \(g\)-orbits within distance \(\rho\) of each
other up to time \(n\), we use charts centered along one orbit and
divide the other into \(b=\lceil n/h\rceil\) segments of length at
most \(h\). Taylor polynomials of degree at most \(m=\lceil r\rceil-1\)
have errors at most \(C_qK_q^h\rho^r\) in value and
\(C_qK_q^h\rho^{r-1}\) in derivative.
Put \(u=\log(1/\rho)\). For \(h=\lfloor cu\rfloor\) with
\(0<c\log K_q<r-1-a-\beta\), we have, as \(u\to\infty\),
\[
 \frac{K_q^h\rho^r}{\rho^a\rho^{1+\beta}}
 =K_q^h\rho^{r-1-a-\beta}\longrightarrow0,\qquad
 b\le1+\frac{2n}{cu}\quad\text{for }cu\ge2.
\]

For segment \(i\), let \(P_i\) collect the Taylor polynomials of the
iterates in the initial coordinate \(v_i\in\R^d\). The \(d\times d\) minors of \(DP_i\) are polynomials
of degree at most \(d(m-1)\) in \(d\) variables. Their span has dimension
at most \(D_0=\binom{dm}{d}\). Choose a basis from these minors with
maximal absolute determinant in fixed coordinates. At each \(v_i\), Cramer's rule bounds every minor in modulus by
\(D_0\) times the largest modulus of a basis minor. With the initial
coordinates included, at most \(D_0+1\) projections suffice
(Lemma~\ref{lem:minor}). Each selected graph therefore has semialgebraic
complexity bounded independently of \(h\). The \(C^1\) case
of the Yomdin--Gromov algebraic lemma then suffices to control all
intermediate iterates (Lemma~\ref{lem:recovery}).

Let \(x(v)\) collect the \(p=db\) selected coordinates and \(F(v)\)
the endpoint differences in \eqref{eq:anchor}. At the initial coordinates
\(v=v(y)\) of the orbit segments of \(y\), put \(J_x=DF(Dx)^{-1}\).
For \(6C\tau=\rho^a\) and sufficiently small \(\rho\),
Lemma~\ref{lem:endpoints} yields
\[
 p-\#\{j:\sigma_j(J_x)>\tau\}\le d+m_{L_y}(\rho^a),
\]
where \(C\) is the chart constant in \eqref{eq:chart-distance}. In Appendix~\ref{sec:semialgebraic}
we use a banded \(LDL^{\mathsf T}\) factorization of
\(J_xJ_x^{\mathsf T}-t^2I\) at a suitable \(t>\tau\) to express the
singular value condition by \(O_d(p)\) polynomial constraints of
bounded degree in \(O_d(p)\) variables. Consequently, the factor
\(e^{C_2p}\) in Lemma~\ref{lem:tube} has \(C_2\) independent of \(b\).

In Section~\ref{sec:one} we combine the estimates of Section~\ref{sec:poly} and
Appendix~\ref{sec:semialgebraic} to prove Proposition~\ref{prop:one}.
If \(\varnothing\ne Z\subset M\), \(\Diam_{d_n^g}Z\le\rho\) and
\(m_{L_y}(\rho^a)\le\ell\) on \(Z\), then \eqref{eq:log-refine} yields
\[
 \log r_n^g(Z,\rho^{1+\beta})
 \le(d+\ell)\beta u+C'_q b
 \le(d+\ell)\beta u+C'_q\left(1+\frac{2n}{cu}\right).
\]
Here \(r_n^g\) is defined in \eqref{eq:orbit-cover}.
For \(\zeta_s=(1+\beta)^s\zeta_0\) as in \eqref{eq:scales} and fixed \(N\ge1\), the errors satisfy
\[
 \lim_{n\to\infty}\frac{C'_q}{n}
 \sum_{s=0}^{N-1}\left(1+\frac{2n}{c\zeta_s}\right)
 =\frac{2C'_q}{c}\sum_{s=0}^{N-1}\frac1{\zeta_s}
 \le\frac{2C'_q(1+\beta)}{c\beta\zeta_0}.
\]
We group the points \(y\) by \((m_{L_y}(e^{-a\zeta_s}))_{0\le s<N}\).
Within each group we sum \eqref{eq:scale-interval} and apply
\eqref{eq:count-integral} from Lemma~\ref{lem:spectrum}. The resulting
coefficient \((1+\beta)/a\) of \(\Delta_n^g(y)\) can be made arbitrarily
close to \(1/(r-1)\) from above. This proves Proposition~\ref{prop:bowen}.
Since ergodicity for \(f\) need not imply ergodicity for \(f^q\),
we average over the \(q\) starting times in \eqref{eq:phases}
to obtain Proposition~\ref{prop:local-loss}.

To include points without full backward orbits, Section~\ref{sec:proof}
realizes \(f\) as a factor of a homeomorphism \(T\) restricted to a forward
invariant clopen set. Lemma~\ref{lem:lift-comparison} transfers
\eqref{eq:compensation} to \(T\). Inequality
\eqref{eq:lift-compensation} then verifies the criterion in Theorem~\ref{thm:BD}.
For a related criterion see Luo and Yang~\cite[Theorem~1.1 and Appendix~A]{LY}.

In Section~\ref{sec:local} we use \eqref{eq:katok-compare} to bound the
Katok entropy defect at scale \(s\) by Newhouse local entropy at scale
\(2s\). Together with \eqref{eq:compensation}, this yields the identity
\eqref{eq:regular} used in the transfinite induction. For finite ordinals, Ruelle's inequality
implies the sharper coefficients in Theorem~\ref{thm:accumulation}.
We also deduce a finite partition estimate (Corollary~\ref{prop:measure}).
For \(1<r\le2\) on manifolds without boundary, Luo and
Yang~\cite[Theorem~B]{LY} proved the corresponding estimate on \(M\)
with coefficient \(1/(r-1)\) and an error tending to zero as \(q\to\infty\).

\section{Local covering estimates}\label{sec:bowen}

\subsection{Volume growth and Bowen balls}
On each component of \(M\) let \(d_M\) be the Riemannian distance.
Assign to points in distinct components a fixed distance larger than
the diameter of every component. For \(g\in C(M,M)\), \(n\ge0\) and \(\varepsilon>0\), put
\begin{equation}\label{eq:bowen-metric}
d_n^g(y,z)=\max_{0\le j\le n}d_M(g^jy,g^jz),\qquad
B_n^g(z,\varepsilon)=\{y\in M:d_n^g(y,z)\le\varepsilon\}.
\end{equation}
For \(S\subset M\) and \(\delta>0\), define
\begin{equation}\label{eq:orbit-cover}
r_n^g(S,\delta)=\min\left\{\#\mathcal U:S\subset\bigcup_{U\in\mathcal U}U,\
 \Diam_{d_n^g}U\le\delta\text{ for every }U\in\mathcal U\right\}.
\end{equation}

Let \(A\) be a linear map between \(d\)-dimensional inner product spaces
with singular values \(\sigma_1(A)\ge\cdots\ge\sigma_d(A)\).
Since \(\|\wedge^j A\|=\prod_{i=1}^j\sigma_i(A)\) for \(1\le j\le d\) and \(\|\wedge^0 A\|=1\),
\[
 \Phi(A)=\log\max_{0\le j\le d}\|\wedge^j A\|
 =\sum_{i=1}^d\log^+\sigma_i(A).
\]
Let \(g\in C^1(M,M)\), \(y\in M\) and \(n,k\ge1\).
By \(\Phi(AB)\le\Phi(A)+\Phi(B)\),
\[
 \Phi(D_y g^{n+k})=\Phi(D_{g^ny}g^k\circ D_yg^n)
 \le\Phi(D_y g^n)+\Phi(D_{g^ny}g^k).
\]
In particular,
\begin{equation}\label{eq:orbit-defect}
 \Delta_n^g(y):=\sum_{j=0}^{n-1}\Phi(D_{g^jy}g)-\Phi(D_yg^n)\ge0.
\end{equation}

For each \(q\ge1\) we define \(\Lambda_{f,q}\) on \(\inv_f(M)\) by
\begin{equation}\label{eq:finite-time}
 \Lambda_{f,q}(\mu)=\frac1q\int_M\Phi(D_x f^q)\,d\mu(x).
\end{equation}
For \(q,k\ge1\), integrating the inequality for \(\Phi(D_y f^{q+k})\) and using \((f^q)_*\mu=\mu\), we obtain
\[
 (q+k)\Lambda_{f,q+k}(\mu)\le q\Lambda_{f,q}(\mu)+k\Lambda_{f,k}(\mu).
\]
By the multiplicative ergodic theorem applied to \(Df\)~\cite[Theorem~1 and (2)]{Ruelle},
\[
 \lim_{q\to\infty}\frac1q\Phi(D_xf^q)
 =\sum_{i=1}^d\chi_i^+(x)
 \qquad\text{for \(\mu\)-almost every \(x\)}.
\]
Since \(0\le q^{-1}\Phi(D_xf^q)\le \max_{y\in M}\Phi(D_yf)\),
dominated convergence and Fekete's lemma yield
\begin{equation}\label{eq:finite-growth}
 \Lambda_f(\mu)=\lim_{q\to\infty}\Lambda_{f,q}(\mu)
 =\inf_{q\ge1}\Lambda_{f,q}(\mu).
\end{equation}
For \(g=f^q\), invariance of \(\mu\) and \eqref{eq:orbit-defect} yield
\begin{equation}\label{eq:mean-defect}
\begin{aligned}
 \frac1{qn}\int_M\Delta_n^g\,d\mu
 &=\frac1q\int_M\Phi(D_y g)\,d\mu(y)
   -\frac1{qn}\int_M\Phi(D_y f^{qn})\,d\mu(y)\\
 &=\Lambda_{f,q}(\mu)-\Lambda_{f,qn}(\mu)
 \xrightarrow[n\to\infty]{}\Lambda_{f,q}(\mu)-\Lambda_f(\mu).
 \end{aligned}
\end{equation}

We assume \(d\ge1\) throughout the rest of this section and
Sections~\ref{sec:poly} and~\ref{sec:one}.

In Section~\ref{sec:local-estimate} we use \eqref{eq:min-phase} to bound
\(\Delta_n^g(f^by)\) for at least a fraction \(1/q\) of a separated set,
with the same \(b\) for all these points. We apply the following estimate to their images under \(f^b\).

\begin{proposition}\label{prop:bowen}
Fix an integer \(q\ge1\) and put \(g=f^q\).
For each \(\kappa>1/(r-1)\) there is an \(\varepsilon=\varepsilon(q,\kappa)>0\)
such that for every \(\delta>0\) one can find a constant
\(D_{q,\delta}=D(q,\kappa,\delta)\ge0\) satisfying
\[
 \log r_n^g(Y,\delta)
 \le\kappa\max_{y\in Y}\lfloor\Delta_n^g(y)\rfloor+(\kappa d+2)n+D_{q,\delta}
\]
for every \(n\ge1\), \(z\in M\) and nonempty subset \(Y\)
of \(B_n^g(z,\varepsilon)\).
\end{proposition}

\subsection{Small singular values of the orbit operator}

Let \(g\in C^1(M,M)\), \(y\in M\) and \(n\ge1\).
Put \(E_j=T_{g^jy}M\) for \(0\le j\le n\).
Define \(L_y:\bigoplus_{j=0}^n E_j\to\bigoplus_{j=1}^n E_j\) by
\begin{equation}\label{eq:orbit}
 (L_yv)_{j+1}=v_{j+1}-D_{g^jy}g\,v_j\quad\text{for }0\le j<n.
\end{equation}
All direct sums are orthogonal, and we use the induced operator norms.

Given \(w\in\bigoplus_{j=1}^n E_j\), we may choose \(v_0\in E_0\)
arbitrarily and solve \(L_yv=w\) successively by
\(v_{j+1}=D_{g^jy}g\,v_j+w_{j+1}\) for \(0\le j<n\).
Thus \(L_y\) is onto and
\[
 \operatorname{rank}L_y=nd,\quad
 \ker L_y=\{(D_yg^j v_0)_{j=0}^n:v_0\in E_0\}.
\]

Let \(T:E\to F\) be a linear map between finite-dimensional inner product
spaces and put \(s=\min\{\dim E,\dim F\}\).
We write \(\sigma_1(T)\ge\cdots\ge\sigma_s(T)\ge0\) for its singular values,
counted with multiplicity. For \(t>0\), put
\begin{equation}\label{eq:small-count}
 m_T(t)=\#\{j:0<\sigma_j(T)\le t\}.
\end{equation}
Since \(\ker(T^*T)=\ker T\), we have
\begin{equation}\label{eq:low-space}
 \dim\operatorname{Ran}\mathbf1_{[0,t^2]}(T^*T)=\dim\ker T+m_T(t),
\end{equation}
where \(\mathbf1_I(A)\) denotes the spectral projection of a self-adjoint
operator \(A\) associated with \(I\).

The following estimate is due to Luo and Yang~\cite[Lemma~3.1]{LY}.
We include a proof using the Gram matrix of the linearized orbit.

\begin{lemma}\label{lem:spectrum}
For every \(g\in C^1(M,M)\), \(y\in M\) and \(n\ge1\), the operator \(L_y\) in \eqref{eq:orbit} satisfies
\begin{equation}\label{eq:spectrum}
\sum_{j=1}^{nd}\log^+\bigl(\sigma_j(L_y)^{-1}\bigr)
\le nd+\Delta_n^g(y).
\end{equation}
\end{lemma}

\begin{proof}
Write \(A_j=D_{g^jy}g\) for \(0\le j<n\) and
\(B_j=A_{j-1}\cdots A_0=D_yg^j\) for \(1\le j\le n\).
Since \(\operatorname{rank}L_y=nd\),
\begin{equation}\label{eq:log-balance}
 \sum_{i=1}^{nd}\log^+\bigl(\sigma_i(L_y)^{-1}\bigr)
 =\sum_{i=1}^{nd}\log^+\sigma_i(L_y)-\log\|\wedge^{nd}L_y\|.
\end{equation}
Write \(L_y=U-V\), where
\[
 Uv=(v_1,\ldots,v_n),\quad Vv=(A_0v_0,\ldots,A_{n-1}v_{n-1}).
\]
By the min--max principle, \(\sigma_i(L_y)\le\|U\|+\sigma_i(V)=1+\sigma_i(V)\).
Since \(VV^*=\bigoplus_{j=0}^{n-1}A_jA_j^*\), we have
\(\sum_{i=1}^{nd}\log^+\sigma_i(V)=\sum_{j=0}^{n-1}\Phi(A_j)\).
Using \(1+s\le2\max\{1,s\}\) for \(s\ge0\), we obtain
\begin{equation}\label{eq:positive-logs}
 \sum_{i=1}^{nd}\log^+\sigma_i(L_y)
 \le\sum_{i=1}^{nd}\log(1+\sigma_i(V))
 \le nd\log 2+\sum_{j=0}^{n-1}\Phi(A_j).
\end{equation}

Let \(E=\bigoplus_{j=1}^n E_j\) and define \(C:E\to E\) by \(Cu=L_y(0,u)\).
By \eqref{eq:orbit}, \(C\) is block lower triangular with identity diagonal
blocks, so \(\det C=1\). For \(v\in E_0\) put \(Wv=(B_1v,\ldots,B_nv)\).
Since \(L_y(v,Wv)=0\),
\[
 L_y=\begin{pmatrix}-CW&C\end{pmatrix}
 =C\begin{pmatrix}-W&I\end{pmatrix},\quad
 L_yL_y^*=C(I+WW^*)C^* .
\]
By Sylvester's determinant identity and the min--max principle,
\[
 \begin{aligned}
 \|\wedge^{nd}L_y\|^2
 &=\det(L_yL_y^*)=\det(I+WW^*)=\det(I+W^*W)\\
 &=\det\left(I+\sum_{j=1}^n B_j^*B_j\right)
 \ge\det(I+B_n^*B_n)\\
 &=\prod_{i=1}^d(1+\sigma_i(B_n)^2)\ge e^{2\Phi(B_n)}.
 \end{aligned}
\]
Substituting this bound in \eqref{eq:log-balance} and using \eqref{eq:positive-logs}, we obtain
\[
 \sum_{i=1}^{nd}\log^+\bigl(\sigma_i(L_y)^{-1}\bigr)
 \le nd\log 2+\sum_{j=0}^{n-1}\Phi(A_j)-\Phi(B_n)
 \le nd+\Delta_n^g(y).\qedhere
\]
\end{proof}

\subsection{Refinement and summation over scales}
The identity \(\int_0^\infty\mathbf 1_{\{\sigma\le e^{-t}\}}\,dt
=\log^+(\sigma^{-1})\) holds for every \(\sigma>0\).
Applying it to the \(nd\) singular values of \(L_y\) and using
\eqref{eq:spectrum}, we obtain
\begin{equation}\label{eq:count-integral}
 \int_0^\infty m_{L_y}(e^{-t})\,dt
 =\sum_{j=1}^{nd}\log^+(\sigma_j(L_y)^{-1})
 \le nd+\Delta_n^g(y).
\end{equation}
For \(a>0\) and \(0<\rho<1\), \eqref{eq:low-space} and \(\dim\ker L_y=d\) imply
\[
 \dim\operatorname{Ran}\mathbf1_{[0,\rho^{2a}]}(L_y^*L_y)
 =d+m_{L_y}(\rho^a).
\]

The following estimate, proved in Section~\ref{sec:one}, applies when
this dimension is at most \(d+\ell\) throughout \(Z\).

\begin{proposition}\label{prop:one}
Let \(q\ge1\) be an integer, \(g=f^q\) and \(a,\beta>0\) with \(a+\beta<r-1\).
There exist constants \(u_*\ge2\) and \(C_*>0\) such that the following holds.

Let \(n\ge1\) and \(\ell\ge0\) be integers. For \(u\ge u_*\), put \(\rho=e^{-u}\)
and let \(Z\subset M\) be nonempty with \(\Diam_{d_n^g}Z\le\rho\).
If \(m_{L_y}(\rho^a)\le\ell\) for every \(y\in Z\), then
\begin{equation}\label{eq:refine}
 \log r_n^g(Z,\rho^{1+\beta})
 \le (d+\ell)\beta u+C_*\left(1+\frac nu\right).
\end{equation}
\end{proposition}

\begin{proof}[Proof of Proposition~\ref{prop:bowen}]
Put \(g=f^q\). Each application of \eqref{eq:refine} replaces \(u\) by \((1+\beta)u\).
Since \(v\mapsto m_{L_y}(e^{-v})\) is nonincreasing, for \(a,\beta,u>0\) we have
\begin{equation}\label{eq:scale-interval}
 \beta u\,m_{L_y}(e^{-au})
 =\frac{1+\beta}{a}\left(au-\frac{au}{1+\beta}\right)m_{L_y}(e^{-au})
 \le\frac{1+\beta}{a}\int_{au/(1+\beta)}^{au}m_{L_y}(e^{-v})\,dv .
\end{equation}
The intervals in \eqref{eq:scale-interval} for \(u\) and \((1+\beta)u\)
are adjacent. Choose \(1/\kappa<a<r-1\) and then \(\beta>0\) so small that
\begin{equation}\label{eq:exponent}
 a+\beta<r-1,\quad \frac{1+\beta}{a}<\kappa .
\end{equation}

Let \(u_*,C_*\) be as in Proposition~\ref{prop:one}.
For \(\zeta_0\ge u_*\) and \(s=0,1,\ldots\), put
\begin{equation}\label{eq:scales}
 \zeta_s=(1+\beta)^s\zeta_0,\quad \rho_s=e^{-\zeta_s}.
\end{equation}
Choose \(\zeta_0\) so large that
\begin{equation}\label{eq:initial-scale}
 C_*\sum_{s\ge0}\frac{1}{\zeta_s}
 =\frac{C_*(1+\beta)}{\beta\zeta_0}\le1.
\end{equation}

Set \(\varepsilon=\varepsilon(q,\kappa)=\rho_0/2\).
Fix \(n\ge1\), \(z\in M\) and a nonempty set \(Y\subset B_n^g(z,\varepsilon)\).
For \(\delta\ge\rho_0\) we have \(r_n^g(Y,\delta)=1\), since
\(\Diam_{d_n^g}Y\le2\varepsilon=\rho_0\).
Suppose \(0<\delta<\rho_0\) and choose \(N\ge1\) so that
\(\rho_N\le\delta<\rho_{N-1}\).

To sum \eqref{eq:scale-interval} at a fixed \(y\), we group the points
of \(Y\) according to the values of the map
\[
 \mathbf m:Y\to\{0,\ldots,nd\}^N,\quad
 \mathbf m(y)=\bigl(m_{L_y}(\rho_s^a)\bigr)_{s=0}^{N-1}.
\]
Let \(\mathcal I=\mathbf m(Y)\). For \(\mathbf c=(c_0,\ldots,c_{N-1})\in\mathcal I\),
write \(Y_{\mathbf c}=\mathbf m^{-1}(\{\mathbf c\})\). Then
\[
 Y=\bigsqcup_{\mathbf c\in\mathcal I}Y_{\mathbf c},\quad
 \#\mathcal I\le(nd+1)^N.
\]

Put \(K=\max_{y\in Y}\lfloor\Delta_n^g(y)\rfloor\). This maximum exists
since \(\lfloor\Delta_n^g\rfloor\) takes only finitely many values on \(M\).
Fix \(\mathbf c\in\mathcal I\) and \(y\in Y_{\mathbf c}\).
For \(0\le s<N\), \eqref{eq:scales} implies
\[
 c_s=m_{L_y}(e^{-a\zeta_s}),\quad
 \zeta_{s+1}-\zeta_s=\beta\zeta_s,\quad
 \frac{a\zeta_{s+1}}{1+\beta}=a\zeta_s.
\]
Summing \eqref{eq:scale-interval} with \(u=\zeta_s\) for \(0\le s<N\)
and using \eqref{eq:count-integral}, \eqref{eq:exponent} and
\(\Delta_n^g(y)<K+1\), we get
\begin{equation}\label{eq:scale-spectrum}
\begin{aligned}
 \sum_{s=0}^{N-1}c_s(\zeta_{s+1}-\zeta_s)
 &\le\frac{1+\beta}{a}\int_{a\zeta_0/(1+\beta)}^{a\zeta_{N-1}}m_{L_y}(e^{-v})\,dv\\
 &\le\frac{1+\beta}{a}\bigl(nd+\Delta_n^g(y)\bigr)
 \le\kappa(nd+K+1).
\end{aligned}
\end{equation}

Put \(R_s=r_n^g(Y_{\mathbf c},\rho_s)\) for \(0\le s\le N\).
For each \(0\le s<N\), let \(\mathcal V_s\) be a cover of \(Y_{\mathbf c}\)
by \(R_s\) nonempty subsets of \(Y_{\mathbf c}\) of \(d_n^g\)-diameter
at most \(\rho_s\).
Since \(m_{L_x}(\rho_s^a)=c_s\) for all \(x\in Y_{\mathbf c}\) and
\(\rho_{s+1}=\rho_s^{1+\beta}\), Proposition~\ref{prop:one} applied
to each \(V\in\mathcal V_s\) yields
\[
 R_{s+1}\le\sum_{V\in\mathcal V_s}r_n^g(V,\rho_{s+1})
 \le R_s\exp\left((d+c_s)\beta\zeta_s+
 C_*\left(1+\frac{n}{\zeta_s}\right)\right).
\]
As \(R_0=1\) and \(\beta\zeta_s=\zeta_{s+1}-\zeta_s\), it follows from
\eqref{eq:initial-scale} and \eqref{eq:scale-spectrum} that
\begin{equation}\label{eq:profile-cover}
\begin{aligned}
\log R_N
 &=\sum_{s=0}^{N-1}\log\frac{R_{s+1}}{R_s}\\
 &\le d(\zeta_N-\zeta_0)+\sum_{s=0}^{N-1}c_s(\zeta_{s+1}-\zeta_s) +C_*\sum_{s=0}^{N-1}\left(1+\frac{n}{\zeta_s}\right)\\
 &\le d(\zeta_N-\zeta_0)+\kappa(nd+K+1)+C_*N+n .
\end{aligned}
\end{equation}

Since \(\rho_N\le\delta\) and \(\#\mathcal I\le(nd+1)^N\), \eqref{eq:profile-cover} implies
\[
\begin{aligned}
 \log r_n^g(Y,\delta)
 &\le\log\sum_{\mathbf c\in\mathcal I}r_n^g(Y_{\mathbf c},\rho_N)\\
 &\le N\log(nd+1)+\max_{\mathbf c\in\mathcal I}
       \log r_n^g(Y_{\mathbf c},\rho_N)\\
 &\le \kappa K+(\kappa d+1)n+N\log(nd+1)\\
 &\quad+d(\zeta_N-\zeta_0)+\kappa+C_*N.
\end{aligned}
\]
For fixed \(q,\kappa,\delta\), neither \(N\) nor \(\zeta_N\) depends on
\(n,z,Y\). The result follows since \(N\log(nd+1)-n\) is bounded above.
\end{proof}

\section{Polynomial approximation on orbit segments}\label{sec:poly}

Fix integers \(q,n\ge1\) and put \(g=f^q\).
Let \(0=t_0<t_1<\cdots<t_b=n\) be a subdivision with integer
endpoints and write \(h_i=t_i-t_{i-1}\). For \(1\le i\le b\) we shall
approximate the map \(x_i\mapsto(g^jx_i)_{j=0}^{h_i}\), \(x_i\in M\),
by its Taylor polynomial in local coordinates.

\subsection{Matching the endpoints of consecutive segments}\label{sec:endpoint-matching}

The \(b\) segments form a single orbit segment of length \(n\) if and only if
\(g^{h_i}x_i=x_{i+1}\) for \(1\le i<b\).
Fix \(y\in M\). Linearizing at \(x_i=g^{t_{i-1}}y\), we obtain
\[
 D_{x_i}g^{h_i}u_i=u_{i+1}\quad\text{for }1\le i<b,
\]
where \(u_i\in T_{x_i}M\) for \(1\le i\le b\).

As in \eqref{eq:orbit}, write \(E_j=T_{g^jy}M\).
Let \(\Theta_j:E_j\to\R^d\) be linear isomorphisms such that
\(\|\Theta_j\|\,\|\Theta_k^{-1}\|\le C\) for all \(0\le j,k\le n\),
where \(C\ge1\). In these coordinates \(L_y\) is represented by
\(L:(\R^d)^{n+1}\to(\R^d)^n\),
\begin{equation}\label{eq:chart-operator}
 (Lv)_{j+1}=v_{j+1}-T_jv_j,\quad
 T_j=\Theta_{j+1}D_{g^jy}g\,\Theta_j^{-1}
 \quad\text{for }0\le j<n.
\end{equation}

For \(u=(u_i)_{i=1}^b\in\bigoplus_{i=1}^b T_{x_i}M\), define
\(w_i=(w_{i,0},\ldots,w_{i,h_i})\) by
\begin{equation}\label{eq:within}
 w_{i,0}=\Theta_{t_{i-1}}u_i,\quad
 w_{i,j+1}=T_{t_{i-1}+j}w_{i,j}\quad\text{for }0\le j<h_i.
\end{equation}
Let \(U\subset\bigoplus_{i=1}^b(\R^d)^{h_i+1}\) be the space of
all such \(w=(w_1,\ldots,w_b)\). By \eqref{eq:chart-operator},
\[
 w_{i,h_i}=T_{t_i-1}\cdots T_{t_{i-1}}w_{i,0}
 =\Theta_{t_i}D_{x_i}g^{h_i}u_i.
\]
Thus the linearized endpoint equations read \(Jw=0\), where
\(J:U\to(\R^d)^{b-1}\) is given by
\begin{equation}\label{eq:jumps}
 (Jw)_i=w_{i,h_i}-w_{i+1,0}
 =\Theta_{t_i}\bigl(D_{x_i}g^{h_i}u_i-u_{i+1}\bigr)
 \quad\text{for }1\le i<b.
\end{equation}

\begin{lemma}\label{lem:matching}
For any subdivision as above, \(\dim U=db\) and \(J\) is onto.
With the notation of \eqref{eq:small-count}, for \(0<t\le1/2\) we have
\begin{equation}\label{eq:chart-comparison}
 m_J(t)\le m_{L_y}(3Ct).
\end{equation}
\end{lemma}

\begin{proof}
The recurrence \eqref{eq:within} determines \(w_i\) from \(w_{i,0}\).
On \(\ker J\) we also have \(w_{i+1,0}=w_{i,h_i}\) for \(i<b\)
by \eqref{eq:jumps}.
Thus the initial coordinates induce the isomorphisms
\[
\begin{aligned}
 U&\longrightarrow(\R^d)^b,& w&\longmapsto(w_{i,0})_{i=1}^b,\\
 \ker J&\longrightarrow\R^d,& w&\longmapsto w_{1,0}.
\end{aligned}
\]
Hence \(\dim U=db\), \(\dim\ker J=d\) and
\(\operatorname{rank}J=(b-1)d\). If \(b=1\), then \(m_J(t)=0\)
and \eqref{eq:chart-comparison} follows. Assume \(b\ge2\).

The operators in \eqref{eq:orbit} and \eqref{eq:chart-operator} are related by
\[
 L_y=\left(\bigoplus_{j=1}^n\Theta_j^{-1}\right)L
       \left(\bigoplus_{j=0}^n\Theta_j\right).
\]
By the min--max principle,
\[
 \sigma_i(L_y)\le
 \max_{1\le j\le n}\|\Theta_j^{-1}\|\,
 \max_{0\le k\le n}\|\Theta_k\|\,\sigma_i(L)\le C\sigma_i(L).
\]
Since \(\operatorname{rank}L=\operatorname{rank}L_y=nd\), for every \(t>0\) we have
\begin{equation}\label{eq:chart-count}
 m_L(t)\le m_{L_y}(Ct).
\end{equation}
At each common endpoint \(t_i\) we retain \(w_{i+1,0}\).
More precisely, define \(\mathcal R:U\to(\R^d)^{n+1}\) by
\[
  (\mathcal Rw)_s=
 \begin{cases}
 w_{i,s-t_{i-1}},&t_{i-1}\le s<t_i,\quad 1\le i\le b,\\
 w_{b,h_b},&s=n.
 \end{cases}
\]
For \(1\le s\le n\), \eqref{eq:chart-operator} and \eqref{eq:within} imply
\[
 (L\mathcal Rw)_s=
 \begin{cases}
 w_{i+1,0}-T_{t_i-1}w_{i,h_i-1}=-(Jw)_i,&s=t_i,\quad 1\le i<b,\\
 0,&\text{otherwise}.
 \end{cases}
\]
Thus \(\|L\mathcal Rw\|=\|Jw\|\). For \(1\le i<b\) the omitted coordinate is \(w_{i,h_i}=(\mathcal Rw)_{t_i}+(Jw)_i\), so
\[
\begin{aligned}
 \|w\|^2&=\|\mathcal Rw\|^2+\sum_{i=1}^{b-1}\|(\mathcal Rw)_{t_i}+(Jw)_i\|^2\\
 &\le\|\mathcal Rw\|^2+2\sum_{i=1}^{b-1}\|(\mathcal Rw)_{t_i}\|^2+2\|Jw\|^2
 \le 3\|\mathcal Rw\|^2+2\|Jw\|^2.
\end{aligned}
\]

For \(0<t\le1/2\) let \(W_t=\operatorname{Ran}\mathbf1_{[0,t^2]}(J^*J)\).
By \eqref{eq:low-space}, \(\dim W_t=\dim\ker J+m_J(t)=d+m_J(t)\).
For \(w\in W_t\) we have \(\|Jw\|\le t\|w\|\), so
\[
 \begin{aligned}
 \tfrac12\|w\|^2&\le(1-2t^2)\|w\|^2\le3\|\mathcal Rw\|^2,\\
 \|L\mathcal Rw\|&=\|Jw\|\le t\|w\|\le\sqrt6\,t\|\mathcal Rw\|.
 \end{aligned}
\]
Thus \(\mathcal R\) is injective on \(W_t\) and
\(\|Lv\|\le3t\|v\|\) for \(v\in\mathcal R(W_t)\).
Applying the min--max principle to \(L^*L\) and using
\eqref{eq:low-space} and \eqref{eq:chart-count}, we obtain
\[
 d+m_J(t)=\dim \mathcal R(W_t)
 \le\dim\operatorname{Ran}\mathbf1_{[0,9t^2]}(L^*L)
 =d+m_L(3t)\le d+m_{L_y}(3Ct).\qedhere
\]
\end{proof}

\subsection{Taylor approximation in local coordinates}\label{sec:selection}
Write \(r=m+\theta\) with \(m=\lceil r\rceil-1\) and \(0<\theta\le1\).
Let \(\Omega\subset\R^k\) be open or a closed half-space. For
\(F:\Omega\to\R^\ell\) we write \(\|D^sF\|_\infty=\sup_{v\in\Omega}\|D^sF(v)\|\),
with \(D^0F=F\). We take derivatives up to the boundary of a half-space and put
\[
 [D^mF]_\theta=\sup_{v\ne w}
   \frac{\|D^mF(v)-D^mF(w)\|}{\|v-w\|^\theta},\qquad
 \|F\|_{m,\theta}=\sum_{s=0}^m\|D^sF\|_\infty+[D^mF]_\theta .
\]
When \(\theta=1\), a \(C^r\) map on a convex domain satisfies
\([D^mF]_1\le\|D^{m+1}F\|_\infty\).

\begin{lemma}\label{lem:composition}
Let \(H\ge1\). There exists \(K=K(d,r,H)\ge2\) such that whenever \(N\ge1\) and \(F_1,\ldots,F_N:\R^d\to\R^d\) are \(C^{m,\theta}\) maps with \(\max_s\|F_s\|_{m,\theta}\le H\),
\[
 [D^m(F_N\circ\cdots\circ F_1)]_\theta\le K^N .
\]
\end{lemma}

\begin{proof}
For \(F,G:\R^d\to\R^d\) of finite \(C^{m,\theta}\) norm, define
\(a(x,y)=(0,F(x))\) and \(b(x,y)=G(y)\) on \(\R^{2d}\).
Then \(\|a\|_{m,\theta}=\|F\|_{m,\theta}\),
\(\|b\|_{m,\theta}=\|G\|_{m,\theta}\) and
\((b\circ(\mathrm{Id}+a))(x,0)=G(F(x))\).
Restricting to \(\R^d\times\{0\}\) and applying the composition estimate
of Nenning and Rainer~\cite[Theorem~2.7, (2.4)]{NenningRainer},
we obtain
\[
 \|G\circ F\|_{m,\theta}
 \le\|b\circ(\mathrm{Id}+a)\|_{m,\theta}
 \le C_{d,r}\|G\|_{m,\theta}(1+\|F\|_{m,\theta})^r .
\]
Put \(G_j=F_N\circ\cdots\circ F_j\) and
\(K=\max\{2,H,C_{d,r}(1+H)^r\}\). For \(1\le j<N\),
\(G_j=G_{j+1}\circ F_j\), so \(\|G_j\|_{m,\theta}\le K\|G_{j+1}\|_{m,\theta}\).
Iterating this inequality, we obtain
\[
 [D^mG_1]_\theta\le\|G_1\|_{m,\theta}
 \le K^{N-1}\|F_N\|_{m,\theta}\le K^N.\qedhere
\]
\end{proof}

Fix a finite smooth atlas \((U_a,\phi_a)\) of \(M\) with each \(U_a\)
connected. Let \(V_a,W_a\) be open subsets of \(U_a\) such that
\[
 M=\bigcup_a V_a,\quad
 \overline V_a\subset W_a\subset\overline W_a\subset U_a.
\]
In boundary charts, derivatives are taken up to the boundary.
Since the charts are locally bi-Lipschitz and each \(\overline W_a\)
is compact, there is a constant \(C\ge1\) such that for all \(a,b\),
\begin{equation}\label{eq:chart-distance}
\begin{gathered}
 C^{-1}d_M(x,y)\le\|\phi_a(x)-\phi_a(y)\|\le C d_M(x,y)
 \quad\text{for }x,y\in W_a,\\
 \|D_x\phi_a\|\,\|(D_y\phi_b)^{-1}\|\le C
 \quad\text{for }x\in\overline W_a,\ y\in\overline W_b.
\end{gathered}
\end{equation}

Fix \(z\in M\). For \(0\le s\le n\), choose \(a_s\) with \(g^sz\in V_{a_s}\)
and put \(c_s=\phi_{a_s}(g^sz)\), \(\varphi_s=\phi_{a_s}-c_s\).
For \(0\le t\le n\) and \(0\le j\le n-t\), let
\[
 G_j^{(t)}=\varphi_{t+j}\circ g^j\circ\varphi_t^{-1}
 \quad\text{on }\varphi_t\bigl(U_{a_t}\cap g^{-j}(U_{a_{t+j}})\bigr).
\]
We denote by \(P_j^{(t)}\) the Taylor polynomial of \(G_j^{(t)}\) of order
\(m\) at the origin. Since \(G_j^{(t)}(0)=0\),
\[
 P_j^{(t)}(v)=\sum_{i=1}^m\frac{1}{i!}D^iG_j^{(t)}(0)[v,\ldots,v].
\]

\begin{lemma}\label{lem:taylor}
There exist constants \(\varepsilon_*>0\), \(C_q\ge1\) and \(K_q\ge2\),
depending only on \(f,q,r\), the atlas and the sets \(V_a,W_a\),
with the following property.

Let \(0<\rho\le\varepsilon_*\) and \(y\in B_n^g(z,\rho)\).
For \(0\le t\le n\) we have \(g^ty\in W_{a_t}\) and
\(v=\varphi_t(g^ty)\) satisfies \(\|v\|\le C\rho\).
Moreover, for \(0\le j\le n-t\) and \(s=0,1\),
\begin{equation}\label{eq:Taylor}
 \|D^sG^{(t)}_j(v)-D^sP^{(t)}_j(v)\|\le C_q K_q^j\rho^{r-s}.
\end{equation}
\end{lemma}

\begin{proof}
The segment joining \(0\) to \(v\) need not be contained in the domain
of \(G_j^{(t)}\). We therefore extend the local expressions of \(g\)
to \(\R^d\) before composing them.

For each pair of charts \(\phi_a,\phi_b\), put
\[
 K_{ab}=\overline V_a\cap g^{-1}(\overline V_b),\quad
 O_{ab}=W_a\cap g^{-1}(W_b).
\]
Choose a smooth cutoff \(\chi_{ab}\) on \(M\) supported in \(O_{ab}\)
and equal to \(1\) on an open set \(N_{ab}\) with
\(K_{ab}\subset N_{ab}\subset O_{ab}\).
Let \(\Omega_a=\R^d\) if \(\phi_a\) is an interior chart and
\(\Omega_a=\R^{d-1}\times[0,\infty)\) otherwise.
Define \(F_{ab}\colon\Omega_a\to\R^d\) by
\[
 F_{ab}(v)=
 \begin{cases}
 \chi_{ab}(x)\phi_b(gx),&v=\phi_a(x),\ x\in O_{ab},\\
 0,&v\notin\phi_a(O_{ab}).
 \end{cases}
\]
Then \(F_{ab}\in C_c^r(\Omega_a,\R^d)\), since
\(\phi_a(\operatorname{supp}\chi_{ab})\) is a compact subset of \(\phi_a(O_{ab})\).

If \(\Omega_a=\R^d\), put \(\widetilde F_{ab}=F_{ab}\).
Otherwise write \(v=(u,s)\in\R^{d-1}\times\R\) and let
\(\lambda_1,\ldots,\lambda_{m+1}\) solve the Vandermonde system
\[
 \sum_{k=1}^{m+1}\lambda_k(-k)^j=1\quad\text{for }0\le j\le m.
\]
For \(m=1\) this gives \((\lambda_1,\lambda_2)=(3,-2)\).
Define
\begin{equation}\label{eq:reflection}
 \widetilde F_{ab}(u,s)=
 \begin{cases}
 F_{ab}(u,s),&s\ge0,\\[3pt]
 \displaystyle\sum_{k=1}^{m+1}\lambda_k F_{ab}(u,-ks),&s<0.
 \end{cases}
\end{equation}
With \(H_k(u,s)=(u,\max\{s,-ks\})\), we have for \(s\ne0\) and \(|\beta|+j\le m\)
\[
 \partial_u^\beta\partial_s^j\widetilde F_{ab}(u,s)
 =\sum_{k=1}^{m+1}\lambda_k(-k)^j
   (\partial_u^\beta\partial_s^j F_{ab})(H_k(u,s)).
\]
For \(s<0\) this follows by differentiating \eqref{eq:reflection},
and for \(s>0\) from \(\sum_k\lambda_k(-k)^j=1\).
The right-hand side is continuous across \(s=0\), where it equals
\(\partial_u^\beta\partial_s^j F_{ab}(u,0)\).
Thus \(\widetilde F_{ab}\in C_c^m(\R^d,\R^d)\) and the formula holds
also for \(s=0\). Since \(\operatorname{Lip}(H_k)\le k\), we obtain
for \(|\beta|+j=m\)
\[
 [\partial_u^\beta\partial_s^j\widetilde F_{ab}]_\theta
 \le\biggl(\sum_{k=1}^{m+1}|\lambda_k|k^{j+\theta}\biggr)
 [D^m F_{ab}]_\theta.
\]
Hence \(\widetilde F_{ab}\in C_c^{m,\theta}(\R^d,\R^d)\).

For \(0\le s<n\) set
\(\widetilde\psi_s(w)=\widetilde F_{a_s,a_{s+1}}(c_s+w)-c_{s+1}\).
Then
\[
 \|\widetilde\psi_s\|_{m,\theta}
 \le\|\widetilde F_{a_s,a_{s+1}}\|_{m,\theta}+\|c_{s+1}\|
 \le\max_{a,b}\|\widetilde F_{ab}\|_{m,\theta}
 +\max_a\sup_{x\in V_a}\|\phi_a(x)\|.
\]
For \(1\le j\le n-t\) let
\(\widetilde G_j^{(t)}=\widetilde\psi_{t+j-1}\circ\cdots\circ\widetilde\psi_t\).
By Lemma~\ref{lem:composition} there exists \(K_q\ge2\) such that
\begin{equation}\label{eq:composition-cr}
 [D^m\widetilde G_j^{(t)}]_\theta\le K_q^j .
\end{equation}

By compactness we may choose \(\varepsilon_*>0\) so that for all \(a,b\),
\[
 \begin{aligned}
 \overline B_{d_M}(x,\varepsilon_*)&\subset W_a &&\text{for }x\in\overline V_a,\\
 \overline B_{d_M}(x,\varepsilon_*)&\subset N_{ab} &&\text{for }x\in K_{ab}.
 \end{aligned}
\]
Let \(y\in B_n^g(z,\rho)\), \(0<\rho\le\varepsilon_*\).
For \(0\le s\le n\) we have \(g^sy\in W_{a_s}\) and, by \eqref{eq:chart-distance},
\(\|\varphi_s(g^sy)\|\le C\rho\).
For \(0\le s<n\), \(g^sz\in K_{a_s,a_{s+1}}\), so both \(g^sz\) and
\(g^sy\) belong to \(N_{a_s,a_{s+1}}\). On this neighborhood
\(\chi_{a_s,a_{s+1}}=1\), whence
\(\widetilde\psi_s\circ\varphi_s=\varphi_{s+1}\circ g\).

Fix \(0\le t<n\) and \(1\le j\le n-t\). Composing these identities, we obtain
\[
 \widetilde G_j^{(t)}=G_j^{(t)}
 \quad\text{on }\varphi_t\biggl(\bigcap_{\ell=0}^{j-1}
 g^{-\ell}N_{a_{t+\ell},a_{t+\ell+1}}\biggr).
\]
This set is relatively open and contains \(0\) and \(v=\varphi_t(g^ty)\).
By continuity up to the boundary, the two maps have the same derivatives
through order \(m\) at these points.

Put \(R=\widetilde G_j^{(t)}-P_j^{(t)}\). Since \(D^mP_j^{(t)}\) is constant,
\eqref{eq:composition-cr} implies for \(w\in\R^d\)
\[
 \|D^mR(w)\|
 =\|D^m\widetilde G_j^{(t)}(w)-D^m\widetilde G_j^{(t)}(0)\|
 \le K_q^j\|w\|^\theta.
\]
As \(D^sR(0)=0\) for \(0\le s\le m\), we obtain successively for \(s=m-1,\ldots,0\)
\[
 \|D^sR(w)\|
 \le\|w\|\int_0^1\|D^{s+1}R(uw)\|\,du
 \le\frac{K_q^j}{r-s}\|w\|^{r-s}
 \le K_q^j\|w\|^{r-s}.
\]
Taking \(w=v\) and \(s=0,1\), we obtain
\[
 \|D^sG_j^{(t)}(v)-D^sP_j^{(t)}(v)\|
 =\|D^sR(v)\|\le K_q^j\|v\|^{r-s}\le K_q^j(C\rho)^{r-s}.
\]
For \(j=0\) the error is zero. Hence \eqref{eq:Taylor} holds with \(C_q=C^r\).
\end{proof}

\subsection{Selection of coordinates}\label{sec:polynomials}
Fix \(0<\rho\le\varepsilon_*\) and a nonempty set \(Z\subset M\) with
\(\Diam_{d_n^g}Z\le\rho\). Choose \(z\in Z\) and use the charts \(\varphi_s\) centered at \(g^sz\),
\(0\le s\le n\), as in Section~\ref{sec:selection}.

For an integer \(h\ge1\), take the subdivision
\begin{equation}\label{eq:subdivision}
 b=\lceil n/h\rceil,\quad t_i=\min\{ih,n\}\quad\text{for }0\le i\le b.
\end{equation}
Then \(h_i=t_i-t_{i-1}=h\) for \(1\le i<b\) and \(1\le h_b=n-(b-1)h\le h\).
For \(1\le i\le b\) and \(0\le j\le h_i\), write
\(G_{i,j}=G_j^{(t_{i-1})}\) and \(P_{i,j}=P_j^{(t_{i-1})}\). Put
\[
 G_i=(G_{i,0},\ldots,G_{i,h_i}),\quad
 P_i=(P_{i,0},\ldots,P_{i,h_i}).
\]
Here \(G_i\) is defined on the common domain of its components and
\(P_i\) is its Taylor polynomial of order \(m\) at the origin.
Since \(G_{i,0}(v)=v\), we have \(P_{i,0}=\mathrm{Id}_{\R^d}\).

For \(y\in Z\subset B_n^g(z,\rho)\), Lemma~\ref{lem:taylor} implies
\(g^sy\in W_{a_s}\) for \(0\le s\le n\). Put
\begin{equation}\label{eq:initial}
 v_i(y)=\varphi_{t_{i-1}}(g^{t_{i-1}}y),\quad
 v(y)=(v_1(y),\ldots,v_b(y)).
\end{equation}
Then \(v_i(y)\) belongs to the domain of \(G_i\).
In \eqref{eq:chart-operator} we take
\(\Theta_s=D_{g^sy}\varphi_s=D_{g^sy}\phi_{a_s}\).
By \eqref{eq:chart-distance}, \(\|\Theta_j\|\,\|\Theta_k^{-1}\|\le C\)
for all \(j,k\), as required in Section~\ref{sec:endpoint-matching}.
Write \(v_i=v_i(y)\) and \(t=t_{i-1}\). For \(0\le j\le h_i\),
the chain rule and Lemma~\ref{lem:taylor} yield
\begin{equation}\label{eq:orbit-segment}
\begin{gathered}
 G_{i,j}(v_i)=\varphi_{t+j}(g^{t+j}y),\quad \|G_{i,j}(v_i)\|\le C\rho,\\
 DG_{i,j}(v_i)=T_{t+j-1}\cdots T_t .
\end{gathered}
\end{equation}
The empty product is \(I_d\). By \eqref{eq:within}, the map \(U\to(\R^d)^b\),
\(w\mapsto(w_{i,0})_{i=1}^b\), has inverse
\begin{equation}\label{eq:segment-tangent}
(\R^d)^b\longrightarrow U,\quad
 \xi\longmapsto\bigl(DG_i(v_i)\xi_i\bigr)_{i=1}^b.
\end{equation}
For \(0\le j\le h_i\le h\), applying \eqref{eq:Taylor} at \(t=t_{i-1}\) yields
\begin{equation}\label{eq:segment-errors}
\begin{aligned}
 \|DP_{i,j}(v_i)-DG_{i,j}(v_i)\|&\le C_qK_q^h\rho^{r-1}=:\varepsilon,\\
 \|P_{i,j}(v_i)-G_{i,j}(v_i)\|&\le \rho\varepsilon=:\eta .
\end{aligned}
\end{equation}

Even at the origin, \(\|DP_{i,j}(0)\|\) may grow exponentially with \(j\).
Indeed, taking \(y=z\) in \eqref{eq:orbit-segment}, we have \(v_i(z)=0\) and
\[
 DP_{i,j}(0)=DG_{i,j}(0)=T_{t+j-1}\cdots T_t.
\]
At each \(w\in\R^d\) we can choose \(d\) components of \(P_i\) as local
coordinates so that the derivatives of all the \(P_{i,j}\) at \(w\)
are bounded independently of \(h_i\).

Put \(N_i=d(h_i+1)\). Let \(\Pi_{h_i}\) consist of the coordinate projections
\[
 (u_1,\ldots,u_{N_i})\longmapsto(u_{j_1},\ldots,u_{j_d})
 \quad\text{with }1\le j_1<\cdots<j_d\le N_i.
\]
For \(\pi\in\Pi_{h_i}\) write \(p_\pi(w)=\det(\pi DP_i(w))\).
Since \(P_{i,0}=\mathrm{Id}\), the projection \(\pi_0\) onto the first
\(d\) coordinates satisfies \(p_{\pi_0}\equiv1\).
Let \(V\) be the linear span of the minors \(p_\pi\), \(\pi\in\Pi_{h_i}\).
Since each \(p_\pi\) has degree at most \(d(m-1)\),
\[
 1\le\ell:=\dim V\le\dim\R[w_1,\ldots,w_d]_{\le d(m-1)}
 =\binom{dm}{d}=:D_0.
\]

\begin{lemma}\label{lem:minor}
For each \(i\) there is a set \(\mathcal P_i\subset\Pi_{h_i}\) of
cardinality at most \(D_0+1\) which contains \(\pi_0\) and has the
following property. Given \(w\in\R^d\), choose any
\(\pi_i\in\mathcal P_i\) such that
\begin{equation}\label{eq:selection}
 |p_{\pi_i}(w)|=\max_{\pi\in\mathcal P_i}|p_\pi(w)|.
\end{equation}
Then \(A_i=\pi_i\circ P_i\) satisfies
\begin{equation}\label{eq:segment-block}
 |\det DA_i(w)|\ge1,\quad
 \max_{0\le j\le h_i}\|DP_{i,j}(w)DA_i(w)^{-1}\|\le dD_0.
\end{equation}
\end{lemma}

\begin{proof}
Fix coordinates on \(V\). Among all bases of \(V\) formed by the
minors \(p_\pi\), choose \(p_{\alpha_1},\ldots,p_{\alpha_\ell}\) for which
\(\lvert\det(p_{\alpha_1},\ldots,p_{\alpha_\ell})\rvert\) is maximal.
By Cramer's rule, for every \(\pi\in\Pi_{h_i}\) we have
\[
 p_\pi=\sum_{\lambda=1}^\ell c_{\pi\lambda}p_{\alpha_\lambda},
 \quad |c_{\pi\lambda}|\le1\quad\text{for }1\le\lambda\le\ell,
\]
since replacing any column by \(p_\pi\) cannot increase the absolute
value of the determinant.

We take \(\mathcal P_i=\{\pi_0,\alpha_1,\ldots,\alpha_\ell\}\).
For \(w\) and \(\pi_i\) satisfying \eqref{eq:selection}, we have
\[
 |\det DA_i(w)|=|p_{\pi_i}(w)|\ge|p_{\pi_0}(w)|=1
\]
and, for every \(\pi\in\Pi_{h_i}\),
\[
 |p_\pi(w)|\le\sum_{\lambda=1}^{\ell}|p_{\alpha_\lambda}(w)|
 \le\ell\,|p_{\pi_i}(w)|\le D_0|p_{\pi_i}(w)|.
\]

Let \(u\) be a row of \(DP_i(w)\) and let \(M_a(u)\) be obtained
from \(DA_i(w)\) by replacing its \(a\)-th row by \(u\).
Then \(\det M_a(u)\) is either zero or, up to sign, one of the
\(p_\pi(w)\). Applying Cramer's rule once more, we obtain
\[
 \bigl|(uDA_i(w)^{-1})_a\bigr|
 =\frac{|\det M_a(u)|}{|p_{\pi_i}(w)|}
 \le\frac{\max_{\pi\in\Pi_{h_i}}|p_\pi(w)|}{|p_{\pi_i}(w)|}
 \le D_0.
\]
Thus for \(0\le j\le h_i\) each entry of \(DP_{i,j}(w)DA_i(w)^{-1}\)
is bounded in absolute value by \(D_0\). Since this matrix is
\(d\times d\), its norm is at most \(dD_0\).
\end{proof}

\subsection{Differences at the common endpoints}

For \(y\in Z\) and \(1\le i<b\), \eqref{eq:orbit-segment} implies
\[
 G_{i,h_i}(v_i(y))=\varphi_{t_i}(g^{t_i}y)=v_{i+1}(y).
\]
For each \(i\) choose \(\pi_i\in\mathcal P_i\) and put \(A_i=\pi_i\circ P_i\).
Let \(p=db\). For \(v=(v_1,\ldots,v_b)\in\R^p\) define
\begin{equation}\label{eq:anchor}
 x(v)=(A_i(v_i))_{i=1}^b,\quad
 F(v)=\bigl(P_{i,h_i}(v_i)-v_{i+1}\bigr)_{i=1}^{b-1}.
\end{equation}
If \(Dx(v)\) is invertible, the derivative of \(F\) in the local
coordinates \(x\) is \(J_x(v)=DF(v)(Dx(v))^{-1}\).
For \(u\in\R^k\), \(k\ge1\), write \(\|u\|_\infty=\max_{1\le j\le k}|u_j|\).
On \(\R^0\) we set \(\|0\|_\infty=0\).

\begin{lemma}\label{lem:endpoints}
Let \(y\in Z\) and \(v=v(y)\) be as in \eqref{eq:initial}.
Let \(U\) and \(J\) be as in \eqref{eq:within} and \eqref{eq:jumps},
with \(\Theta_s=D_{g^sy}\varphi_s\) in \eqref{eq:chart-operator}.
Assume that each \(\pi_i\) satisfies \eqref{eq:selection} at \(v_i\).
Then, with \(\varepsilon\) and \(\eta\) as in \eqref{eq:segment-errors},
\begin{equation}\label{eq:true-coordinate-bounds}
 |\det Dx(v)|\ge1,\quad \|x(v)\|_\infty\le C\rho+\eta,\quad
 \|F(v)\|_\infty\le\eta.
\end{equation}
For every \(\tau\) with
\begin{equation}\label{eq:perturbation}
 0<\tau\le\frac14,\quad \sqrt d\,\varepsilon\le\frac{\tau}{2},
\end{equation}
the singular values of \(J_x(v)\) satisfy
\begin{equation}\label{eq:large-count}
 p-\#\{j:\sigma_j(J_x(v))>\tau\}
 \le d+m_J(2\tau)\le d+m_{L_y}(6C\tau).
\end{equation}
\end{lemma}

\begin{proof}
Since \(Dx(v)=\operatorname{diag}(DA_1(v_1),\ldots,DA_b(v_b))\),
\eqref{eq:segment-block} implies
\[
 |\det Dx(v)|=\prod_{i=1}^b|\det DA_i(v_i)|\ge1.
\]
By \eqref{eq:orbit-segment} and \eqref{eq:segment-errors},
\[
 \|x(v)\|_\infty\le\max_{i,j}\|P_{i,j}(v_i)\|
 \le\max_{i,j}\|G_{i,j}(v_i)\|+\eta\le C\rho+\eta.
\]
For \(1\le i<b\), we have \(v_{i+1}=G_{i,h_i}(v_i)\), whence, by
\eqref{eq:segment-errors},
\[
 \|(F(v))_i\|=\|P_{i,h_i}(v_i)-G_{i,h_i}(v_i)\|\le\eta.
\]
This proves \eqref{eq:true-coordinate-bounds}.

Assume \eqref{eq:perturbation}. In proving \eqref{eq:large-count} we may
suppose that \(b\ge2\), since \(p=d\) for \(b=1\).

Write \(J_x=J_x(v)\). For \(w\in U\), put \(\xi=(w_{i,0})_{i=1}^b\)
and define \(\mathcal S:U\to\R^p\) by
\[
 \mathcal S w=Dx(v)\xi=\bigl(\pi_i DP_i(v_i)\xi_i\bigr)_{i=1}^b.
\]
By \eqref{eq:segment-tangent}, \(w_i=DG_i(v_i)\xi_i\). Since
\(J_x\mathcal S w=DF(v)\xi\), we obtain from \eqref{eq:jumps} and \eqref{eq:anchor}
\[
 \begin{alignedat}{2}
 ((J-J_x\mathcal S)w)_i
 &=\bigl(DG_{i,h_i}(v_i)-DP_{i,h_i}(v_i)\bigr)\xi_i
 &\quad&\text{for }1\le i<b,\\
 (\mathcal S w)_i-\pi_i w_i
 &=\pi_i\bigl(DP_i(v_i)-DG_i(v_i)\bigr)\xi_i
 &\quad&\text{for }1\le i\le b.
 \end{alignedat}
\]
As each \(\pi_i\) selects \(d\) scalar coordinates, \eqref{eq:segment-errors} implies
\[
 \begin{aligned}
 \|(J-J_x\mathcal S)w\|^2
 &\le\varepsilon^2\sum_{i=1}^{b-1}\|\xi_i\|^2,\\
 \|\mathcal S w-(\pi_i w_i)_{i=1}^b\|^2
 &\le d\sum_{i=1}^b\max_{0\le j\le h_i}
 \|(DP_{i,j}(v_i)-DG_{i,j}(v_i))\xi_i\|^2\\
 &\le d\varepsilon^2\|\xi\|^2.
 \end{aligned}
\]
Both \(\|\xi\|\) and \(\|(\pi_i w_i)_{i=1}^b\|\) are bounded by \(\|w\|\).
Hence, by \eqref{eq:perturbation},
\begin{equation}\label{eq:jump-bounds}
 \|J-J_x\mathcal S\|\le\varepsilon\le\tau/2,\quad
 \|\mathcal S\|\le1+\sqrt d\,\varepsilon\le3/2.
\end{equation}
By Lemma~\ref{lem:matching}, \(J\) is onto. Since
\((J_x\mathcal S)(J_x\mathcal S)^*\le\|\mathcal S\|^2J_xJ_x^*\),
the min--max principle and \eqref{eq:jump-bounds} imply, for \(1\le j\le p-d\),
\[
 0<\sigma_j(J)\le\sigma_j(J_x\mathcal S)+\|J-J_x\mathcal S\|
 \le\|\mathcal S\|\sigma_j(J_x)+\tau/2
 \le\tfrac32\sigma_j(J_x)+\tau/2.
\]
As \(2\tau\le1/2\), it follows from \eqref{eq:chart-comparison} that
\[
 \begin{aligned}[b]
 p-\#\{j:\sigma_j(J_x)>\tau\}
 &=d+\#\{j:\sigma_j(J_x)\le\tau\}\\
 &\le d+\#\{j:0<\sigma_j(J)\le2\tau\}\\
 &=d+m_J(2\tau)\le d+m_{L_y}(6C\tau).
 \end{aligned}\qedhere
\]
\end{proof}

\subsection{Recovering an orbit segment from the selected coordinates}\label{sec:recovery}
Fix \(i\) and \(\pi_i\in\mathcal P_i\). Let \(A_i=\pi_i\circ P_i\) and
\[
 Z_i(\pi_i)=\{y\in Z:|p_{\pi_i}(v_i(y))|\ge |p_\pi(v_i(y))|
                  \text{ for all }\pi\in\mathcal P_i\}.
\]
For a cube \(Q=a_Q+[0,\delta]^d\), \(\delta>0\), put
\begin{equation}\label{eq:segment-set}
 Z_{i,Q}=\{y\in Z_i(\pi_i):A_i(v_i(y))\in Q\}.
\end{equation}
By \eqref{eq:segment-block}, \(A_i\) is locally invertible at each \(v_i(y)\)
with \(y\in Z_i(\pi_i)\), but \(Q\) may meet the domains of several inverse
branches.

\begin{lemma}\label{lem:recovery}
There is a constant \(D_q\ge\sqrt d\), depending only on \(f,q,r\)
and the fixed charts and sets \(V_a,W_a\), such that \(Z_{i,Q}\) can
be covered by at most \(D_q\)
sets \(V\) satisfying
\begin{equation}\label{eq:recovered-diameter}
 \Diam_{d_{h_i}^g}(g^{t_{i-1}}V)\le D_q(\delta+\eta),
\end{equation}
where \(\eta\) is defined in \eqref{eq:segment-errors}.
\end{lemma}

\begin{proof}
Let \(\Gamma\) be the set of all \((w,\zeta)\in[-C\rho,C\rho]^d\times[0,1]^d\)
such that
\[
 A_i(w)=a_Q+\delta\zeta,\qquad
 p_{\pi_i}(w)^2\ge p_\pi(w)^2\quad\text{for all }\pi\in\mathcal P_i.
\]
For \(y\in Z_{i,Q}\), we have \(\|v_i(y)\|\le C\rho\) by
\eqref{eq:orbit-segment} with \(j=0\). It follows from \eqref{eq:segment-set} that
\[
 \left(v_i(y),\frac{A_i(v_i(y))-a_Q}{\delta}\right)\in\Gamma.
\]

Since \(w\) determines \(\zeta\), \(\dim\Gamma\le d\).
Besides the \(4d\) linear inequalities defining the box, there are \(d\)
equations of degree at most \(m\) and at most \(D_0\) nontrivial inequalities
of degree at most \(2d(m-1)\).

Rescale the first \(d\) coordinates to the unit cube and split each weak
inequality into an equality and a strict inequality. We apply the \(C^1\)
Yomdin--Gromov algebraic lemma~\cite[pp.~146--147]{BinyaminiNovikov} to
each nonempty piece.

Returning to the original coordinates, we can cover \(\Gamma\) by the
images of at most \(N(d,m)\) semialgebraic \(C^1\) maps
\((\xi,\zeta):(0,1)^d\to\Gamma\). For a piece of dimension \(\ell<d\)
we use only the first \(\ell\) variables, taking constant maps if \(\ell=0\).

For each of these maps, \(A_i\circ\xi=a_Q+\delta\zeta\).
The rescaling leaves \(\zeta\) unchanged, so
\[
 \|D(A_i\circ\xi)\|_\infty=\delta\|D\zeta\|_\infty
 \le d\delta\max_{1\le k,l\le d}\|\partial_l\zeta_k\|_\infty\le d\delta.
\]
By the definition of \(\Gamma\), \(\pi_i\) satisfies \eqref{eq:selection}
at every \(w=\xi(\lambda)\). For \(0\le j\le h_i\), the chain rule and
\eqref{eq:segment-block} yield
\[
 \begin{aligned}
 D(P_{i,j}\circ\xi)(\lambda)
 &=DP_{i,j}(w)DA_i(w)^{-1}D(A_i\circ\xi)(\lambda),\\
 \|D(P_{i,j}\circ\xi)\|_\infty
 &\le dD_0\|D(A_i\circ\xi)\|_\infty\le d^2D_0\delta.
 \end{aligned}
\]
Since \((0,1)^d\) is convex,
\begin{equation}\label{eq:piece}
 \Diam P_{i,j}\bigl(\xi((0,1)^d)\bigr)
 \le\sqrt d\,\|D(P_{i,j}\circ\xi)\|_\infty\le d^{5/2}D_0\delta.
\end{equation}

Now \(Z_{i,Q}\) is covered by the sets
\[
 V_\xi=\{y\in Z_{i,Q}:v_i(y)\in\xi((0,1)^d)\}.
\]
For \(y,y'\in V_\xi\), \eqref{eq:segment-errors} and \eqref{eq:piece} imply
\[
 \begin{aligned}
 \|G_{i,j}(v_i(y))-G_{i,j}(v_i(y'))\|
 &\le\|P_{i,j}(v_i(y))-P_{i,j}(v_i(y'))\|+2\eta\\
 &\le d^{5/2}D_0\delta+2\eta.
 \end{aligned}
\]
Taking the maximum over \(0\le j\le h_i\) and using \eqref{eq:chart-distance}
and \eqref{eq:orbit-segment}, we obtain
\[
 d_{h_i}^g(g^{t_{i-1}}y,g^{t_{i-1}}y')\le C(d^{5/2}D_0\delta+2\eta).
\]
This proves \eqref{eq:recovered-diameter} with
\(D_q=\max\{\sqrt d,N(d,m),Cd^{5/2}D_0,2C\}\).
\end{proof}

\section{Proof of the one-scale estimate}\label{sec:one}

\subsection{A covering lemma for polynomial maps}
For \(E\subset\R^p\) and \(\delta>0\), put
\begin{equation}\label{eq:cube-cover}
 \mathcal N_\delta(E)=\min\left\{\#A:A\subset\R^p\text{ finite},\ E\subset\bigcup_{a\in A}(a+[0,\delta]^p)\right\},
\end{equation}
with \(\min\varnothing=\infty\). We shall apply the following lemma
to the maps in \eqref{eq:anchor}. Its proof is given in
Appendix~\ref{sec:semialgebraic}.

\begin{lemma}\label{lem:tube}
Let \(b,d,m\ge1\) be integers. Put \(p=db\) and let \(k\) be an integer with \(d\le k\le p\).
Let \(A_1,\ldots,A_b\) and \(H_1,\ldots,H_{b-1}\) be polynomial maps
from \(\R^d\) to \(\R^d\) of degree at most \(m\).
For \(v=(v_1,\ldots,v_b)\in(\R^d)^b\), put
\begin{equation}\label{eq:band-maps}
 x(v)=(A_i(v_i))_{i=1}^b,\quad F(v)=(H_i(v_i)-v_{i+1})_{i=1}^{b-1}.
\end{equation}
Wherever \(Dx(v)\) is invertible, put \(J_x(v)=DF(v)(Dx(v))^{-1}\). Let \(R,\eta,\tau>0\) and let \(E\subset(\R^d)^b\) be such that for every \(v\in E\),
\begin{equation}\label{eq:band-conditions}
\begin{gathered}
 \det Dx(v)\ne0,\quad\|x(v)\|_\infty\le R,\quad \|F(v)\|_\infty\le\eta,\\
 \#\{j:\sigma_j(J_x(v))>\tau\}\ge p-k.
\end{gathered}
\end{equation}
Then for \(\eta/\tau\le\delta\le R\),
\[
 \mathcal N_\delta(x(E))\le e^{C_2p}(R/\delta)^k,
\]
where \(C_2\) depends only on \(d\) and \(m\).
\end{lemma}

\subsection{Covering the orbit segments}

Fix an integer \(q\ge1\) and put \(g=f^q\). Let \(C\) be as in
\eqref{eq:chart-distance}, \(C_q,K_q,\varepsilon_*\) as in
Lemma~\ref{lem:taylor} and \(D_q\) as in Lemma~\ref{lem:recovery}.

\begin{lemma}\label{lem:fixed-length}
Let \(n,h\ge1\) and \(\ell\ge0\) be integers.
For \(0<\rho'\le\rho\le\varepsilon_*\), put
\begin{equation}\label{eq:segment-scales}
 \varepsilon=C_qK_q^h\rho^{r-1},\quad \eta=\rho\varepsilon,\quad
 \delta=\frac{\rho'}{2D_q}.
\end{equation}
Let \(Z\subset M\) be nonempty with \(\Diam_{d_n^g} Z\le\rho\), and let \(\tau\) satisfy
\begin{equation}\label{eq:admissible}
 0<\tau\le\frac14,\quad \eta\le\tau\delta.
\end{equation}
If \(m_{L_y}(6C\tau)\le\ell\) for every \(y\in Z\), then
\begin{equation}\label{eq:log-refine}
 \log r_n^g(Z,\rho')\le k\log\frac{\rho}{\rho'}+C'_q b,
\end{equation}
where \(b=\lceil n/h\rceil\), \(k=\min\{db,d+\ell\}\) and \(C'_q\)
depends only on \(f,q,r\), the charts and \(V_a,W_a\).
\end{lemma}

\begin{proof}
Put \(R=(C+1)\rho\). Since \(D_q\ge\sqrt d\) and \(\rho'\le\rho\),
\eqref{eq:segment-scales} and \eqref{eq:admissible} imply
\[
 \frac{\eta}{\tau}\le\delta=\frac{\rho'}{2D_q}\le\rho\le R.
\]
Using \(\eta=\rho\varepsilon\) and \(\eta\le\tau\delta\), we also obtain
\begin{equation}\label{eq:cube-size}
 \begin{aligned}
 \sqrt d\,\varepsilon
 &=\frac{\sqrt d\,\eta}{\rho}
 \le\frac{\sqrt d\,\tau\rho'}{2D_q\rho}\le\frac{\tau}{2},\\
 D_q(\delta+\eta)
 &\le D_q(1+\tau)\delta=\frac{1+\tau}{2}\rho'\le\rho'.
 \end{aligned}
\end{equation}

Fix \(z\in Z\) and choose the charts along its orbit as in
Section~\ref{sec:polynomials}. For the subdivision \eqref{eq:subdivision},
write \(v_i(y)\) for the initial coordinates in \eqref{eq:initial}.
Since \(Z\subset B_n^g(z,\rho)\)
and \(h_i\le h\), the estimates \eqref{eq:segment-errors} hold at
\(v_i(y)\) for all \(y\in Z\) and \(1\le i\le b\), with
\(\varepsilon,\eta\) as in \eqref{eq:segment-scales}.

Since the maximum in \eqref{eq:selection} is attained, the family
\(\{Z_i(\pi_i):\pi_i\in\mathcal P_i\}\) defined in Section~\ref{sec:recovery}
covers \(Z\) for each \(i\). Put \(\mathcal I=\prod_{i=1}^b\mathcal P_i\).
For \(\boldsymbol\pi=(\pi_1,\ldots,\pi_b)\in\mathcal I\), let
\[
 Z_{\boldsymbol\pi}=\bigcap_{i=1}^b Z_i(\pi_i).
\]
Taking the common refinement of these covers, we obtain
\begin{equation}\label{eq:row-selection-count}
 Z=\bigcup_{\boldsymbol\pi\in\mathcal I}Z_{\boldsymbol\pi},\quad
 \#\mathcal I=\prod_{i=1}^b\#\mathcal P_i\le(D_0+1)^b,
\end{equation}
where the inequality follows from Lemma~\ref{lem:minor}.

Fix \(\boldsymbol\pi\in\mathcal I\). Let \(p=db\) and
\(E_{\boldsymbol\pi}=\{v(y):y\in Z_{\boldsymbol\pi}\}\subset\R^p\).
The maps \(x,F\) in \eqref{eq:anchor}
have the form \eqref{eq:band-maps} with
\(A_i=\pi_i\circ P_i\) for \(1\le i\le b\) and \(H_i=P_{i,h_i}\) for
\(1\le i<b\), all of degree at most \(m\).
For \(v=v(y)\) with \(y\in Z_{\boldsymbol\pi}\), each \(\pi_i\) satisfies
\eqref{eq:selection} at \(v_i\), and \eqref{eq:admissible} and
\eqref{eq:cube-size} imply \eqref{eq:perturbation}. Thus by
\eqref{eq:true-coordinate-bounds} and \eqref{eq:large-count} of Lemma~\ref{lem:endpoints},
\[
\begin{gathered}
 |\det Dx(v)|\ge1,\quad
 \|x(v)\|_\infty\le C\rho+\eta\le R,\quad \|F(v)\|_\infty\le\eta,\\
 p-\#\{j:\sigma_j(J_x(v))>\tau\}
 \le\min\{p,d+m_{L_y}(6C\tau)\}\le\min\{p,d+\ell\}=k.
\end{gathered}
\]
Thus \eqref{eq:band-conditions} holds on \(E_{\boldsymbol\pi}\), and Lemma~\ref{lem:tube}
provides a cover
\(\mathcal Q_{\boldsymbol\pi}\) of \(x(E_{\boldsymbol\pi})\) by cubes of side \(\delta\) with
\begin{equation}\label{eq:selected-cover}
 \#\mathcal Q_{\boldsymbol\pi}=\mathcal N_\delta(x(E_{\boldsymbol\pi}))\le e^{C_2p}(R/\delta)^k.
\end{equation}

For \(Q=Q_1\times\cdots\times Q_b\in\mathcal Q_{\boldsymbol\pi}\), put
\[
 Z_{\boldsymbol\pi,Q}
 =\{y\in Z_{\boldsymbol\pi}:x(v(y))\in Q\}
 =\bigcap_{i=1}^b Z_{i,Q_i},
\]
where the last equality follows from \eqref{eq:anchor} and \eqref{eq:segment-set}.

By Lemma~\ref{lem:recovery} and \eqref{eq:cube-size}, each \(Z_{i,Q_i}\)
can be covered by at most \(D_q\) sets \(V_i\) satisfying
\[
 \Diam_{d_{h_i}^g}(g^{t_{i-1}}V_i)\le D_q(\delta+\eta)\le\rho'.
\]
Taking intersections, we cover \(Z_{\boldsymbol\pi,Q}\)
by at most \(D_q^b\) nonempty sets \(V=V_1\cap\cdots\cap V_b\) with
\[
 \Diam_{d_n^g}V
 =\max_{1\le i\le b}\Diam_{d_{h_i}^g}(g^{t_{i-1}}V)
 \le\max_{1\le i\le b}\Diam_{d_{h_i}^g}(g^{t_{i-1}}V_i)
 \le\rho'.
\]
It follows from \eqref{eq:row-selection-count} and \eqref{eq:selected-cover} that
\begin{equation}\label{eq:conditional-cover}
 \begin{aligned}
 r_n^g(Z,\rho')
 &\le\sum_{\boldsymbol\pi\in\mathcal I}
 \sum_{Q\in\mathcal Q_{\boldsymbol\pi}} r_n^g(Z_{\boldsymbol\pi,Q},\rho')\\
 &\le(D_0+1)^b e^{C_2p}(R/\delta)^k D_q^b.
 \end{aligned}
\end{equation}
Since \(R/\delta=2(C+1)D_q\rho/\rho'\) and \(k\le p=db\),
\eqref{eq:conditional-cover} implies
\[
 \log r_n^g(Z,\rho')
 \le k\log(\rho/\rho')+k\log\big(2(C+1)D_q\big)
     +C_2p+b\log\big((D_0+1)D_q\big).
\]
Thus \eqref{eq:log-refine} holds with
\(C'_q=d\log\big(2(C+1)D_q\big)+dC_2+\log\big((D_0+1)D_q\big)\).
\end{proof}

\subsection{Choice of the segment length}
\begin{proof}[Proof of Proposition~\ref{prop:one}]
Fix \(q\ge1\) and \(a,\beta>0\) with \(a+\beta<r-1\). For \(u>0\) put
\(\rho=e^{-u}\), \(\rho'=\rho^{1+\beta}\) and \(\tau=\rho^a/(6C)\).
We choose \(h\) proportional to \(u\) so that \eqref{eq:admissible}
holds in Lemma~\ref{lem:fixed-length}.
By \eqref{eq:segment-scales},
\begin{equation}\label{eq:side}
 \frac{\eta}{\tau\delta}=12CC_qD_q K_q^h\rho^{r-1-a-\beta}.
\end{equation}
Choose \(c>0\) so that \(\gamma=r-1-a-\beta-c\log K_q>0\).
For \(cu\ge2\) put \(h=\lfloor cu\rfloor\). Then \(cu/2\le h\le cu\),
so \(\eta/(\tau\delta)\le12CC_qD_qe^{-\gamma u}\) by \eqref{eq:side}.
Since \(\tau\le1/4\), we can choose \(u_*\ge2\) independently of \(n,\ell,Z\)
so that \(cu\ge2\),
\(\rho\le\varepsilon_*\) and \eqref{eq:admissible} hold for all \(u\ge u_*\).

Let \(u\ge u_*\) and \(Z\) be as in Proposition~\ref{prop:one}.
We have \(6C\tau=\rho^a\) and \(b=\lceil n/h\rceil\le1+2n/(cu)\).
Thus \eqref{eq:log-refine} and \(k\le d+\ell\) imply
\[
 \log r_n^g(Z,\rho')\le k\beta u+C'_q b
 \le(d+\ell)\beta u+C'_q\left(1+\frac{2n}{cu}\right).
\]
This proves \eqref{eq:refine} with \(C_*=C'_q\max\{1,2/c\}\).
\end{proof}

\section{Newhouse local entropy}\label{sec:partition}

The proof of Theorem~\ref{thm:newhouse} uses the covering estimate of
Section~\ref{sec:bowen} and the following bounds for \(\mu\in\inv_f(M)\).
\begin{equation}\label{eq:elementary}
 h_\mu(f)\le\Lambda_f(\mu)\le dR(f),\quad
 \htop(f)\le dR(f).
\end{equation}
If \(d=0\), then \(M\) is finite and all terms vanish. For \(d\ge1\), \eqref{eq:finite-growth} and
\(\Phi(A)\le d\log^+\|A\|\) imply
\[
 \Lambda_f(\mu)=\lim_{q\to\infty}\Lambda_{f,q}(\mu)
 \le\lim_{q\to\infty}\frac dq\log^+\sup_{x\in M}\|D_xf^q\|=dR(f).
\]
By the variational principle it remains to show \(h_\mu(f)\le\Lambda_f(\mu)\).
For \(\partial M=\varnothing\) this is Ruelle's inequality~\cite[Theorem~2(b) and (2)]{Ruelle}.

Suppose that \(\partial M\ne\varnothing\). Let \(\bar M\) be the double of
\(M\) and \(\varpi:\bar M\to M\) the folding map. In collar coordinates
\(\varpi(z,t)=(z,|t|)\), where \(t\ge0\) on \(M\). The map
\(F_0=f\circ\varpi\) is a continuous extension of \(f\) to \(\bar M\)
and is \(C^1\) on \(\bar M\setminus\partial M\).

Embed \(\bar M\) smoothly in \(\R^a\) and let \(P:U\to\bar M\) be a smooth
retraction of a tubular neighborhood \(U\) onto \(\bar M\).
Applying \eqref{eq:reflection} with \(m=1\) to each component of \(f\)
in the collar, we obtain a \(C^1\) extension \(F:V\to\R^a\) of \(f\)
to a neighborhood \(V\) of \(M\) in \(\bar M\).
As \(F=F_0\) on \(M\), we may take \(V\) so small that the segment joining
\(F_0(x)\) and \(F(x)\) is contained in \(U\) for each \(x\in V\).

Take \(\chi\in C_c^\infty(V)\) such that \(0\le\chi\le1\) and \(\chi=1\)
near \(M\). On \(V\) put
\[
 \bar f=P\circ\bigl(\chi F+(1-\chi)F_0\bigr).
\]
This map agrees with \(F_0\) on \(V\setminus\operatorname{supp}\chi\)
and hence extends by \(F_0\) to \(\bar M\). Since \(\bar f=P\circ F\)
near \(M\), we have \(\bar f\in C^1(\bar M,\bar M)\) and \(\bar f|_M=f\).
For \(x\in M\) and \(j\ge1\),
\begin{equation}\label{eq:double}
 \bar f^j(x)=f^j(x),\quad D_x\bar f^j=D_xf^j.
\end{equation}
The equality of the derivatives on \(\partial M\) follows by continuity
from the interior.

The original metric and the metric induced from \(\R^a\) define \(C\)-equivalent norms on
\(\wedge^k TM\), \(0\le k\le d\), for some \(C\ge1\). Hence \eqref{eq:double} implies
\(\lvert\Lambda_{\bar f,j}(\mu)-\Lambda_{f,j}(\mu)\rvert\le 2j^{-1}\log C\).
By Ruelle's inequality on \(\bar M\) and \eqref{eq:finite-growth},
\[
 h_\mu(f)=h_\mu(\bar f)\le\Lambda_{\bar f}(\mu)=\Lambda_f(\mu).
\]

\subsection{Local entropy at a fixed scale}\label{sec:fixed-scale}
For Newhouse local entropy~\cite{Newhouse} we follow Burguet and
Liao~\cite[Section~2.1]{BL}. In the notation of \eqref{eq:bowen-metric}, for \(n\ge1\) put
\[
 d_n(x,y)=d_{n-1}^f(x,y)=\max_{0\le i<n}d_M(f^ix,f^iy),
 \quad \mathcal B_n(x,s)=\{y\in M:d_n(x,y)<s\}.
\]
A set \(E\subset M\) is \((n,t)\)-separated if \(d_n(x,y)>t\) for all
distinct \(x,y\in E\). For \(Y\subset M\) and \(t>0\), let \(s_n(Y,t)\)
denote the largest cardinality of an \((n,t)\)-separated subset of \(Y\).

For a nonempty Borel set \(F\subset M\) and \(s,t>0\), put
\[
 \begin{gathered}
 H_n(F,s,t)=\frac1n\log\sup_{x\in F}s_n(F\cap\mathcal B_n(x,s),t),\\
 H(F,s,t)=\limsup_{n\to\infty}H_n(F,s,t),\quad
 H(F,s)=\lim_{t\downarrow0}H(F,s,t).
 \end{gathered}
\]
For \(\nu\in\inv_f(M)\) let
\(a_{s,t}(\nu)=\lim_{\sigma\uparrow1}\inf_{\nu(F)>\sigma}H(F,s,t)\).
For ergodic \(\nu\) the Newhouse local entropy at scale \(s\) is
\begin{equation}\label{eq:new-local}
 \hnew_f(M\mid\nu,s):=\lim_{\sigma\uparrow1}\inf_{\nu(F)>\sigma}H(F,s)
 =\lim_{t\downarrow0}a_{s,t}(\nu).
\end{equation}
Both infima are over Borel sets. Since \(H(F,s,t)\le H(F,s)\),
we have \(a_{s,t}(\nu)\le\hnew_f(M\mid\nu,s)\).
Conversely, fix \(t_j\downarrow0\), \(0<\sigma<1\) and \(\eta>0\).
For each \(j\ge1\) choose \(F_j\) with
\[
 \nu(M\setminus F_j)<2^{-j}(1-\sigma),\quad
 H(F_j,s,t_j)<a_{s,t_j}(\nu)+\eta .
\]
For \(F=\bigcap_{j\ge1}F_j\) we have \(\nu(F)>\sigma\) and
\[
 H(F,s)=\sup_{j\ge1}H(F,s,t_j)
 \le\sup_{j\ge1}H(F_j,s,t_j)
 \le\sup_{j\ge1}a_{s,t_j}(\nu)+\eta
 =\lim_{t\downarrow0}a_{s,t}(\nu)+\eta .
\]
Letting \(\sigma\uparrow1\) and then \(\eta\downarrow0\) proves \eqref{eq:new-local}.

To see that \(a_{s,t}\) is Borel, we may restrict the infimum to compact
sets by inner regularity and monotonicity in \(F\).
Let \(\mathcal K(M)\) denote the compact space of nonempty compact subsets
of \(M\) with the Hausdorff metric.

For \(m,n\ge1\), \(H_n(F,s,t)\ge n^{-1}\log m\) if and only if
some \(x,y_1,\ldots,y_m\in F\) satisfy
\[
 d_n(x,y_i)<s\quad\text{for }1\le i\le m,\qquad
 d_n(y_i,y_j)>t\quad\text{for }1\le i<j\le m.
\]
These inequalities persist under small perturbations of the points,
so \(H_n(\cdot,s,t)\) is lower semicontinuous on \(\mathcal K(M)\).
If \(\nu_j\to\nu\) and \(F_j\to F\), then for every \(\epsilon>0\),
\[
 \limsup_{j\to\infty}\nu_j(F_j)
 \le\nu\{x:d_M(x,F)\le\epsilon\}
 \xrightarrow[\epsilon\downarrow0]{}\nu(F).
\]
Hence \((\nu,F)\mapsto\nu(F)\) is upper semicontinuous.
For \(0<\sigma<1\), \(c\in\R\) and \(N\ge1\), the set
\[
 C_N=\left\{(\nu,F):\nu(F)\ge\sigma+\frac1N,\quad
             \sup_{n\ge N}H_n(F,s,t)\le c-\frac1N\right\}
\]
is compact in \(\inv_f(M)\times\mathcal K(M)\). Since \(H(F,s,t)=\limsup_n H_n(F,s,t)\),
\[
 \left\{\nu:\inf_{\nu(F)>\sigma}H(F,s,t)<c\right\}
 =\bigcup_{N\ge1}\operatorname{pr}_1 C_N
\]
is a countable union of compact sets. Here \(\operatorname{pr}_1\) denotes the first projection.
Letting \(\sigma\uparrow1\) along a sequence proves that \(a_{s,t}\) is Borel.
By \eqref{eq:new-local}, so is \(\hnew_f(M\mid\cdot,s)\) on the ergodic measures.
For \(\nu\in\inv_f(M)\) with ergodic decomposition \(\xi_\nu\), put
\begin{equation}\label{eq:harmonic-local}
 \hnew_f(M\mid\nu,s)=\int\hnew_f(M\mid\omega,s)\,d\xi_\nu(\omega).
\end{equation}

For every \(\nu\in\inv_f(M)\) and \(s>0\),
\begin{equation}\label{eq:local-h}
 \hnew_f(M\mid\nu,s)\le h_\nu(f)\le\Lambda_f(\nu).
\end{equation}
In view of \eqref{eq:elementary}, \eqref{eq:harmonic-local} and the ergodic
decomposition formula for entropy, it suffices to prove
\(\hnew_f(M\mid\nu,s)\le h_\nu(f)\) for ergodic \(\nu\).

Fix \(t>0\) and a finite Borel partition \(\mathcal A\) of mesh less than \(t\).
Let \(\mathcal A^{(n)}(x)\) denote the atom of
\(\mathcal A^{(n)}=\bigvee_{j=0}^{n-1}f^{-j}\mathcal A\) containing \(x\).
Fix \(0<\sigma<1\). By the Shannon--McMillan--Breiman theorem and
Egorov's theorem there is a Borel set \(F\) with \(\nu(F)>\sigma\) such that
\(\nu(\mathcal A^{(n)}(x))>0\) for all \(x\in F\) and \(n\ge1\), and
\[
 -\frac1n\log\nu(\mathcal A^{(n)}(x))\longrightarrow h_\nu(f,\mathcal A)
 \quad\text{uniformly on }F.
\]
Let \(E\subset F\) be an \((n,t)\)-separated set of cardinality \(s_n(F,t)\).
Since each atom of \(\mathcal A^{(n)}\) has \(d_n\)-diameter less than \(t\),
the atoms \(\mathcal A^{(n)}(x)\), \(x\in E\), are pairwise disjoint. Thus
\[
 s_n(F,t)\inf_{x\in F}\nu(\mathcal A^{(n)}(x))
 \le\sum_{x\in E}\nu(\mathcal A^{(n)}(x))\le1.
\]
By uniform convergence,
\[
 H_n(F,s,t)\le\frac1n\log s_n(F,t)
 \le\sup_{x\in F}\left(-\frac1n\log\nu(\mathcal A^{(n)}(x))\right)
 \xrightarrow[n\to\infty]{}h_\nu(f,\mathcal A).
\]
Hence \(H(F,s,t)\le h_\nu(f,\mathcal A)\le h_\nu(f)\).
Since \(\sigma\) was arbitrary, \(a_{s,t}(\nu)\le h_\nu(f)\).
Letting \(t\downarrow0\) in \eqref{eq:new-local} proves \eqref{eq:local-h}.

\subsection{From local covers to local entropy}\label{sec:local-estimate}

\begin{proposition}\label{prop:local-loss}
Let \(q\ge1\) be an integer and \(\kappa>1/(r-1)\).
Let \(\varepsilon=\varepsilon(q,\kappa)\) be as in
Proposition~\ref{prop:bowen} if \(d\ge1\), and let \(\varepsilon>0\)
be arbitrary if \(d=0\). Then for every \(\nu\in\inv_f(M)\),
\begin{equation}\label{eq:new-loss}
 \hnew_f(M\mid\nu,\varepsilon)
 \le\kappa\big(\Lambda_{f,q}(\nu)-\Lambda_f(\nu)\big)
      +\frac{\kappa d+2}{q},
\end{equation}
where \(\Lambda_{f,q}\) is defined by \eqref{eq:finite-time}.
\end{proposition}

\begin{proof}
If \(d=0\), then \(s_n(M,t)\le\#M\) and the assertion follows.
Assume \(d\ge1\) and put \(g=f^q\).

Suppose first that \(\nu\) is ergodic for \(f\). It need not be ergodic
for \(g\), so we average over the \(q\) starting times \(0\le b<q\).
By Kingman's subadditive ergodic theorem for \(f\), \eqref{eq:finite-growth}
and the invariance of \(\nu\), for \(\nu\)-almost every \(y\) and all \(0\le b<q\),
\[
 \lim_{n\to\infty}\frac{\Phi(D_{f^by}f^{qn})}{qn}
 =\lim_{j\to\infty}\frac{\Phi(D_{f^by}f^j)}j=\Lambda_f(\nu).
\]
With \(i=qj+b\), \eqref{eq:orbit-defect} and Birkhoff's theorem for \(f\)
yield, for \(\nu\)-almost every~\(y\),
\begin{equation}\label{eq:phases}
\begin{aligned}
 \frac1q\sum_{b=0}^{q-1}\frac{\Delta_n^g(f^by)}{qn}
 &=\frac1{qn}\sum_{i=0}^{qn-1}\frac{\Phi(D_{f^iy}f^q)}q
   -\frac1q\sum_{b=0}^{q-1}\frac{\Phi(D_{f^by}f^{qn})}{qn}\\
 &\xrightarrow[n\to\infty]{}\Lambda_{f,q}(\nu)-\Lambda_f(\nu).
\end{aligned}
\end{equation}

Fix \(0<\sigma<1\) and \(\xi>0\). By Egorov's theorem there is a Borel
set \(F\subset M\) with \(\nu(F)>\sigma\) on which the convergence in
\eqref{eq:phases} is uniform. Hence for all sufficiently large \(n\)
and every \(y\in F\),
\begin{equation}\label{eq:min-phase}
 \min_{0\le b<q}\Delta_n^g(f^by)
 \le\frac1q\sum_{b=0}^{q-1}\Delta_n^g(f^by)
 \le qn\big(\Lambda_{f,q}(\nu)-\Lambda_f(\nu)+\xi\big).
\end{equation}

The minimizing \(b\) in \eqref{eq:min-phase} may depend on \(n\) and \(y\).
For \(N\ge2q\) put \(n=\lfloor N/q\rfloor-1\).
Since \(q\le N-qn<2q\), we have \(1\le N-(b+qn)<2q\) for every \(0\le b<q\).

Given \(t>0\), choose \(\delta>0\) so that
\[
 d_M(z,z')\le\delta\quad\Longrightarrow\quad
 \max_{0\le j<2q}d_M(f^jz,f^jz')\le t.
\]
Let \(\mathcal V\) be a cover of \(M\) by \(A_\delta\) sets of diameter at most \(\delta\).
For \(Y\subset M\) and \(0\le b<q\), we have
\begin{equation}\label{eq:block-comparison}
 s_N(Y,t)\le A_\delta\,r_n^g(f^bY,\delta).
\end{equation}
Indeed, let \(\mathcal U\) be a cover of \(f^bY\) realizing
\(r_n^g(f^bY,\delta)\). The sets \(V\cap f^{-b}U\), \(V\in\mathcal V\),
\(U\in\mathcal U\), cover \(Y\). For \(y,y'\in V\cap f^{-b}U\) and \(0\le j\le n\),
\[
 d_M(y,y')\le\delta,\quad
 d_M(f^{b+qj}y,f^{b+qj}y')\le\delta.
\]
For \(0\le i<N\), write \(i=a+\ell\) with
\(a\in\{0,b,b+q,\ldots,b+qn\}\) and \(0\le\ell<2q\).
Thus \(d_N(y,y')\le t\), and each \(V\cap f^{-b}U\) contains at most one
point of an \((N,t)\)-separated set.

For \(N\) sufficiently large and \(x\in F\), let \(E\) be an
\((N,t)\)-separated subset of \(F\cap\mathcal B_N(x,\varepsilon)\)
of largest cardinality. For \(0\le b<q\), put
\[
 E_b=\{y\in E:\Delta_n^g(f^by)\le qn\bigl(\Lambda_{f,q}(\nu)-\Lambda_f(\nu)+\xi\bigr)\}.
\]
By \eqref{eq:min-phase}, \(E=\bigcup_{b=0}^{q-1}E_b\). Choose \(b\)
with \(\#E_b\ge\#E/q\). Since \(E_b\) is \((N,t)\)-separated,
\eqref{eq:block-comparison} implies
\[
 s_N(F\cap\mathcal B_N(x,\varepsilon),t)
 =\#E\le q\,\#E_b\le qA_\delta\,r_n^g(f^bE_b,\delta).
\]
Since \(b+qn<N\), for every \(y\in E_b\) we have
\[
 d_n^g(f^by,f^bx)
 =\max_{0\le j\le n}d_M(f^{b+qj}y,f^{b+qj}x)
 \le d_N(y,x)<\varepsilon.
\]
Thus \(f^bE_b\subset B_n^g(f^bx,\varepsilon)\), and by the choice of \(E_b\),
\[
 \max_{z\in f^bE_b}\lfloor\Delta_n^g(z)\rfloor
 \le qn\bigl(\Lambda_{f,q}(\nu)-\Lambda_f(\nu)+\xi\bigr).
\]
Applying Proposition~\ref{prop:bowen} and taking the supremum over \(x\in F\), we obtain
\[
 H_N(F,\varepsilon,t)
 \le\frac{qn}{N}\kappa\bigl(\Lambda_{f,q}(\nu)-\Lambda_f(\nu)+\xi\bigr)
 +\frac nN(\kappa d+2)+\frac{\log(qA_\delta)+D_{q,\delta}}{N}.
\]
For fixed \(t\), both \(A_\delta\) and \(D_{q,\delta}\) are independent
of \(N\). As \(qn/N\to1\), it follows that
\[
 H(F,\varepsilon,t)\le
 \kappa\bigl(\Lambda_{f,q}(\nu)-\Lambda_f(\nu)+\xi\bigr)
 +\frac{\kappa d+2}{q}.
\]
As \(F\) is independent of \(t\), we may let \(t\downarrow0\).
Since \(\nu(F)>\sigma\), letting \(\sigma\uparrow1\) in \eqref{eq:new-local}
and then \(\xi\downarrow0\) proves \eqref{eq:new-loss} for ergodic \(\nu\).

For general \(\nu\) with ergodic decomposition \(\xi_\nu\),
\eqref{eq:finite-time} and subadditivity yield, for \(j\ge1\),
\[
 \int\Lambda_{f,j}(\omega)\,d\xi_\nu(\omega)=\Lambda_{f,j}(\nu),\qquad
 0\le\Lambda_{f,j}(\omega)\le\Lambda_{f,1}(\omega).
\]
Since \(\Lambda_{f,1}\) is bounded, \eqref{eq:finite-growth} and dominated
convergence imply \(\int\Lambda_f(\omega)\,d\xi_\nu(\omega)=\Lambda_f(\nu)\).
As \(\varepsilon(q,\kappa)\) is independent of \(\omega\), we may integrate
\eqref{eq:new-loss} against \(\xi_\nu\) and apply \eqref{eq:harmonic-local}.
\end{proof}

\begin{corollary}\label{cor:majorants}
For each integer \(q\ge1\), let \(\kappa_q=1/(r-1)+1/q\) and let
\(\varepsilon_q\) be as in Proposition~\ref{prop:local-loss} for \(\kappa=\kappa_q\).
Set
\begin{equation}\label{eq:psi}
 \Psi=\frac{\Lambda_f}{r-1},\quad
 \Psi_q=\kappa_q\Lambda_{f,q}+\frac{\kappa_qd+2}{q}.
\end{equation}
Then the functions \(\Psi_q\) are continuous and affine on \(\inv_f(M)\)
and converge pointwise to \(\Psi\). Moreover, for every \(q\ge1\)
and every \(\nu\in\inv_f(M)\),
\begin{equation}\label{eq:compensation}
 \Psi(\nu)+\hnew_f(M\mid\nu,\varepsilon_q)\le\Psi_q(\nu).
\end{equation}
\end{corollary}

\begin{proof}
Each \(\Psi_q\) is continuous and affine by \eqref{eq:finite-time}.
The pointwise convergence follows from \eqref{eq:finite-growth} and
\(\kappa_q\to1/(r-1)\). Taking \(\kappa=\kappa_q\) in \eqref{eq:new-loss}, we obtain
\[
 \hnew_f(M\mid\nu,\varepsilon_q)
 \le\Psi_q(\nu)-\kappa_q\Lambda_f(\nu)
 =\Psi_q(\nu)-\Psi(\nu)-\frac{\Lambda_f(\nu)}q,
\]
which proves \eqref{eq:compensation} since \(\Lambda_f(\nu)\ge0\).
\end{proof}

\begin{proof}[Proof of Theorem~\ref{thm:newhouse}]
Fix \(\mu\in\inv_f(M)\) and \(\gamma>0\).
Choose \(q\) with \(\Psi_q(\mu)<\Psi(\mu)+\gamma\) and set \(s=\varepsilon_q\).
Then \(V=\{\nu\in\inv_f(M):\Psi_q(\nu)<\Psi(\mu)+\gamma\}\)
is a weak\(^*\) neighborhood of \(\mu\). For every \(\nu\in V\),
\eqref{eq:compensation} implies
\[
 \hnew_f(M\mid\nu,s)
 \le\Psi_q(\nu)-\Psi(\nu)<\frac{\Lambda_f(\mu)-\Lambda_f(\nu)}{r-1}+\gamma .
 \qedhere
\]
\end{proof}

\subsection{Tail entropy}\label{sec:tail}
\begin{proof}[Proof of Corollary~\ref{cor:tail}]
Let \(\mu\in\inv_f(M)\). Given \(\gamma>0\), choose \(s>0\) and a
neighborhood \(V\) of \(\mu\) as in Theorem~\ref{thm:newhouse}.
For every \(\nu\in V\), \eqref{eq:local-h} and \eqref{eq:new-bound} imply
\[
 r\hnew_f(M\mid\nu,s)
 \le\Lambda_f(\nu)+(r-1)\hnew_f(M\mid\nu,s)
 \le\Lambda_f(\mu)+(r-1)\gamma.
\]
By monotonicity in the radius,
\[
 U_f(\mu)\le\limsup_{\nu\to\mu}\hnew_f(M\mid\nu,s)
 \le\frac{\Lambda_f(\mu)}r+\frac{r-1}{r}\gamma.
\]
Letting \(\gamma\downarrow0\) proves the pointwise bound.

For \(s_k\downarrow0\), the functions
\(h_k(\nu)=h_\nu(f)-\hnew_f(M\mid\nu,s_k)\)
form an entropy structure~\cite[Section~2.4]{Bur}.
With \(d_n(x,y)\ge t\) in place of \(d_n(x,y)>t\), the separation
number of \(Y\) lies between \(s_n(Y,t)\) and \(s_n(Y,t/2)\), so \(H(F,s)\)
is unchanged.

By the tail variational principle of Downarowicz~\cite[5.1.4]{DStr}
and its extension to noninvertible maps~\cite{BurTail}
(see also~\cite[(1), p.~340]{Bur}), the pointwise bound implies
\[
 \begin{aligned}
 h^*(f)=\lim_{s\downarrow0}H(M,s)
 &=\sup_{\mu\in\inv_f(M)}\lim_{k\to\infty}\limsup_{\nu\to\mu}
     \bigl(h_\nu(f)-h_k(\nu)\bigr)\\
 &=\sup_{\mu\in\inv_f(M)}U_f(\mu)
 \le\frac1r\sup_{\mu\in\inv_f(M)}\Lambda_f(\mu).
 \end{aligned}
\]

We include a proof of the variational formula~\cite[p.~344]{Bur}
\begin{equation}\label{eq:volume-rate}
 R_d(f)=\max_{\mu\in\inv_f(M)}\Lambda_f(\mu).
\end{equation}
Put \(A_n(x)=\Phi(D_xf^n)\) for \(n\ge0\) and \(L=\max_M A_1\).
For every \(\nu\in\inv_f(M)\), \eqref{eq:finite-growth} implies
\[
 \Lambda_f(\nu)=\lim_{n\to\infty}\frac1n\int_M A_n\,d\nu
 \le\lim_{n\to\infty}\frac1n\max_M A_n=R_d(f).
\]

Conversely, let \(x_n\) maximize \(A_n\) and put
\(\mu_n=n^{-1}\sum_{j=0}^{n-1}\delta_{f^jx_n}\).
Let \(\mu\) be the weak\(^*\) limit of a subsequence \((\mu_{n_k})\).
Then \(\mu\) is \(f\)-invariant since
\(f_*\mu_n-\mu_n=n^{-1}(\delta_{f^nx_n}-\delta_{x_n})\to0\).

Fix \(q\ge1\). For \(n\ge q\), subadditivity and \(0\le A_j\le jL\) give
\[
 \begin{aligned}
 n\int_M A_q\,d\mu_n
 &\ge\sum_{j=0}^{n-q} A_q(f^jx_n)
 \ge\sum_{j=0}^{n-q}(A_{j+q}-A_j)(x_n)\\
 &=\sum_{j=0}^{q-1}(A_{n-j}-A_j)(x_n)
 \ge qA_n(x_n)-q(q-1)L,
 \end{aligned}
\]
where \(A_{n-j}-A_j\ge A_n-A_j\circ f^{n-j}-A_j\ge A_n-2jL\).
Dividing by \(nq\) and letting \(n=n_k\to\infty\), we obtain
\[
 R_d(f)\le\lim_{k\to\infty}\frac1q\int_M A_q\,d\mu_{n_k}
 =\frac1q\int_M A_q\,d\mu=\Lambda_{f,q}(\mu),
\]
since \(A_q\) is continuous. Taking the infimum over \(q\) gives
\(R_d(f)\le\Lambda_f(\mu)\) by \eqref{eq:finite-growth}.

Thus \(h^*(f)\le R_d(f)/r\le dR(f)/r\) by \eqref{eq:elementary}.
The bound \(\hsex(f)\le\htop(f)+R_d(f)/(r-1)\) follows from
\eqref{eq:volume-rate} and \eqref{eq:extension-top} in Section~\ref{sec:realization}.
\end{proof}

\section{Realization by a symbolic extension}\label{sec:proof}

We apply the symbolic extension theorem of Boyle and Downarowicz~\cite{BD}
to the Newhouse entropy structure
\(h_k(\omega)=h_\omega(T)-\hnew_T(X\mid\omega,s_k)\)
of Section~\ref{sec:tail}. We use the formulation of Burguet and
Liao~\cite[Theorem~1 and the paragraph following it]{BL}.

\begin{theorem}[Symbolic extension criterion]\label{thm:BD}
Let \(T\) be a homeomorphism of a compact metric space \(X\)
with \(\htop(T)<\infty\). Let \(G:\inv_T(X)\to[0,\infty)\) be
affine and upper semicontinuous. Suppose that for some sequence
\(s_k\downarrow0\) and every \(\omega\in\inv_T(X)\),
\begin{equation}\label{eq:criterion}
 \lim_{k\to\infty}
 \limsup_{\substack{\omega'\to\omega\\\omega'\text{ ergodic}}}
 \big(G(\omega')+\hnew_T(X\mid\omega',s_k)\big)\le G(\omega),
\end{equation}
where we take \(\sup\varnothing=-\infty\). Then there is a symbolic extension
\(\varphi:(Y,\sigma)\to(X,T)\) such that for every \(\omega\in\inv_T(X)\),
\begin{equation}\label{eq:realization}
 \max_{\substack{\eta\in\inv_\sigma(Y)\\\varphi_*\eta=\omega}}
 h_\eta(\sigma)=h_\omega(T)+G(\omega).
\end{equation}
\end{theorem}

\subsection{An enlargement of the inverse limit}
The zeroth coordinate projection from the inverse limit of \(f\) need
not be onto \(M\). We shall apply Theorem~\ref{thm:BD} to the left shift
\(T\) on
\[
 X=\{x\in M_*^{\mathbb Z}:x_{j+1}=f(x_j)\text{ whenever }x_j\in M\},
\]
where \(M_*=M\sqcup\{\star\}\) and \(\star\) is isolated. The set
\(\operatorname{graph}(f)\cup(\{\star\}\times M_*)\) of admissible pairs
is closed in \(M_*^2\), so \(X\) is compact and \(T\) is a homeomorphism.

The clopen set \(X_0=\{x\in X:x_0\in M\}\) is forward invariant.
For \(y\in M\), the point \(x=(\ldots,\star,\star,y,fy,f^2y,\ldots)\)
with \(x_0=y\) belongs to \(X_0\). Thus \(p:X_0\to M\), \(p(x)=x_0\), satisfies
\begin{equation}\label{eq:factor-zero}
 p\circ T|_{X_0}=f\circ p,\quad p(X_0)=M.
\end{equation}

Write \(X_\infty=X\cap M^{\mathbb Z}\) for the inverse limit of \(f\)
and let \(e=(\star)_{j\in\mathbb Z}\). We have
\[
 T^jX_0=\{x\in X:x_{-j}\in M\}\downarrow X_\infty,
 \quad T^{-j}X_0=\{x\in X:x_j\in M\}\uparrow X\setminus\{e\}.
\]
For \(\omega\in\inv_T(X)\) we have \(\omega(T^jX_0)=\omega(X_0)\)
for all \(j\in\mathbb Z\) and hence
\[
 \omega(X_\infty)=\omega(X_0)=1-\omega(\{e\}).
\]
By compactness and \eqref{eq:factor-zero},
\[
 p(X_\infty)=\bigcap_{j\ge0}p(T^jX_0)=\bigcap_{j\ge0}f^j(M).
\]
Every \(\mu\in\inv_f(M)\) gives full measure to this intersection,
since \(\mu(f^j(M))=1\) for all \(j\ge0\).

For \(\mu\in\inv_f(M)\), let \(\widehat\mu\) denote its invariant lift to
\(X_\infty\), extended by zero to \(X\). By Arbieto and
Cabezas~\cite[Propositions~3 and~4]{ArbietoCabezas}, this lift is unique
and \(h_{\widehat\mu}(T)=h_\mu(f)\).

\begin{lemma}\label{lem:lift}
The map
\[
 \inv_f(M)\longrightarrow\{\omega\in\inv_T(X):\omega(X_0)=1\},
 \quad \mu\longmapsto\widehat\mu,
\]
is an affine homeomorphism. Moreover, \(\widehat\mu\) is ergodic if and
only if \(\mu\) is ergodic.

Let \(\omega\in\inv_T(X)\) and \(t=\omega(X_0)\). Then there exists
\(\mu\in\inv_f(M)\) such that
\begin{equation}\label{eq:mixture}
 \omega=t\widehat\mu+(1-t)\delta_e,\qquad h_\omega(T)=t h_\mu(f),
\end{equation}
where \(p_*(\omega|_{X_0})=t\mu\). In particular, \(\htop(T)=\htop(f)\).
\end{lemma}

\begin{proof}
Since \(\omega(X_\infty)=\omega(X_0)\) for every \(\omega\in\inv_T(X)\),
the image of \(\mu\mapsto\widehat\mu\) is the compact face
\(\{\omega\in\inv_T(X):\omega(X_0)=1\}\).
The inverse map \(\omega\mapsto p_*(\omega|_{X_0})\) is continuous and affine
since \(X_0\) is clopen. Thus \(\mu\mapsto\widehat\mu\) is an affine homeomorphism by compactness.
The extreme points of this face are precisely the ergodic measures it contains.

Let \(\omega\in\inv_T(X)\) and \(t=\omega(X_0)\). As
\(\omega(X_\infty)=t=1-\omega(\{e\})\), we have
\(\omega|_{X_0}=\omega|_{X_\infty}\) and
\(\omega=\omega|_{X_\infty}+(1-t)\delta_e\).
For \(t>0\), the normalized restriction \(t^{-1}\omega|_{X_\infty}\)
is the lift of \(\mu=t^{-1}p_*(\omega|_{X_0})\).
For \(t=0\), we have \(\omega=\delta_e\) and may take any \(\mu\in\inv_f(M)\).
By the affinity of entropy,
\[
 h_\omega(T)=t h_{\widehat\mu}(T)+(1-t)h_{\delta_e}(T)=t h_\mu(f).
\]
The variational principle now implies \(\htop(T)=\htop(f)\).
\end{proof}

\subsection{Local entropy in the inverse limit}
Let \(d_*\) be the extension of \(d_M\) to \(M_*\) given by
\(d_*(y,\star)=1+\Diam M\) for \(y\in M\).
For \(x,x'\in X\) and \(n\ge1\), put
\[
 d_X(x,x')=\sup_{i\in\mathbb Z}2^{-|i|}d_*(x_i,x'_i),\quad
 d_{X,n}(x,x')=\max_{0\le j<n}d_X(T^jx,T^jx').
\]
Define \(\mathcal B_n^T,s_n^T,H_T\) as in Section~\ref{sec:fixed-scale},
with \(d_{X,n}\) in place of \(d_n\).

\begin{lemma}\label{lem:lift-comparison}
For every \(v>0\) there exists \(C_v>0\) such that for all \(A\subset M\) and \(n\ge1\),
\begin{equation}\label{eq:lift-separation}
 s_n^T(X_\infty\cap p^{-1}A,v)\le C_v\,s_n(A,v).
\end{equation}
If \(\omega=t\widehat\mu+(1-t)\delta_e\) as in \eqref{eq:mixture}, then for every \(s>0\),
\begin{equation}\label{eq:lift-local}
 \hnew_T(X\mid\omega,s)\le t\,\hnew_f(M\mid\mu,s).
\end{equation}
\end{lemma}

\begin{proof}
For \(x,x'\in X_\infty\), we have
\[
 \begin{aligned}
 d_{X,n}(x,x')
 &=\sup_{i\in\mathbb Z}\max_{0\le j<n}2^{-|i-j|}d_M(x_i,x'_i)\\
 &=\max\bigl\{d_X(x,x'),d_X(T^{n-1}x,T^{n-1}x'),d_n(p(x),p(x'))\bigr\}.
 \end{aligned}
\]
Indeed, for \(0\le i<n\) the weight is maximal at \(j=i\) and \(x_i=f^ip(x)\).
For \(i<0\) and \(i\ge n\) it is maximal at \(j=0\) and \(j=n-1\), respectively.

Choose a finite partition \(\mathcal P\) of \(X_\infty\) with mesh less than \(v\)
and put \(C_v=(\#\mathcal P)^2\).
Let \(E\subset X_\infty\cap p^{-1}A\) be an \((n,v)\)-separated set for \(T\).
For each atom \(D\) of \(\mathcal P\vee T^{-(n-1)}\mathcal P\) we have
\(\Diam D<v\) and \(\Diam T^{n-1}D<v\). It follows that
\(d_n(p(x),p(x'))=d_{X,n}(x,x')>v\) for any two distinct points \(x,x'\in E\cap D\).
Thus \(p\) is one-to-one on \(E\cap D\) and \(p(E\cap D)\) is \((n,v)\)-separated in \(A\). Hence
\[
 \#E=\sum_D\#p(E\cap D)\le(\#\mathcal P)^2s_n(A,v)=C_v\,s_n(A,v).
\]

Let \(F\subset M\) be a Borel set and put \(\widehat F=X_\infty\cap p^{-1}F\).
Assume that \(\widehat F\ne\varnothing\). For each \(x\in\widehat F\) we have
\(p(\widehat F\cap\mathcal B_n^T(x,s))\subset F\cap\mathcal B_n(p(x),s)\).
By \eqref{eq:lift-separation},
\[
 s_n^T(\widehat F\cap\mathcal B_n^T(x,s),v)
 \le C_v\,s_n(F\cap\mathcal B_n(p(x),s),v)
 \le C_v e^{nH_n(F,s,v)}.
\]
Taking the supremum over \(x\in\widehat F\) and then the upper limit as
\(n\to\infty\), we have
\[
 H_T(\widehat F,s,v)
 \le\limsup_{n\to\infty}\left(H_n(F,s,v)+\frac{\log C_v}{n}\right)=H(F,s,v).
\]
Letting \(v\downarrow0\) yields \(H_T(\widehat F,s)\le H(F,s)\).

Now let \(\nu\in\inv_f(M)\) be ergodic. By Lemma~\ref{lem:lift}, so is \(\widehat\nu\).
Since \(\widehat\nu(\widehat F)=\nu(F)\) for every Borel set \(F\subset M\),
we have for \(0<\sigma<1\)
\[
 \inf_{\widehat\nu(D)>\sigma}H_T(D,s)
 \le\inf_{\nu(F)>\sigma}H_T(\widehat F,s)
 \le\inf_{\nu(F)>\sigma}H(F,s).
\]
Letting \(\sigma\uparrow1\) and using \eqref{eq:new-local}, we obtain
\(\hnew_T(X\mid\widehat\nu,s)\le\hnew_f(M\mid\nu,s)\).
Since the affine homeomorphism \(\mu\mapsto\widehat\mu\) preserves ergodicity,
the same inequality holds for every \(\nu\in\inv_f(M)\) by
\eqref{eq:harmonic-local}. Together with \(\hnew_T(X\mid\delta_e,s)=0\),
this proves \eqref{eq:lift-local}.
\end{proof}

\subsection{Realization of the extension entropy}\label{sec:realization}
\begin{proof}[Proof of Theorem~\ref{thm:main}]
By Lemma~\ref{lem:lift} and \eqref{eq:elementary},
\(\htop(T)=\htop(f)\le dR(f)<\infty\). For
\(\omega=t\widehat\mu+(1-t)\delta_e\) as in \eqref{eq:mixture}, set
\(G(\omega)=t\Psi(\mu)\). To verify \eqref{eq:criterion}, let \(q\ge1\) and put
\[
 \begin{aligned}
 G_q(\omega)&:=t\Psi_q(\mu)\\
 &=\frac1q\int_{X_0}
 \bigl(\kappa_q\Phi(D_{x_0}f^q)+\kappa_q d+2\bigr)\,d\omega(x),
 \end{aligned}
\]
where we used \eqref{eq:psi} and \(p_*(\omega|_{X_0})=t\mu\).
Since \(X_0\) is clopen, the integrand extends continuously by zero to \(X\),
so that \(G_q\) is continuous and affine.
By Corollary~\ref{cor:majorants},
\begin{equation}\label{eq:extension-value}
 0\le G(\omega)=\lim_{q\to\infty}G_q(\omega)=\inf_{q\ge1}G_q(\omega).
\end{equation}
Thus \(G\) is affine and upper semicontinuous.

For \(0<s\le\varepsilon_q\), monotonicity in \(s\), \eqref{eq:lift-local}
and \eqref{eq:compensation} imply
\begin{equation}\label{eq:lift-compensation}
 \begin{aligned}
 G(\omega)+\hnew_T(X\mid\omega,s)
 &\le t\bigl(\Psi(\mu)+\hnew_f(M\mid\mu,\varepsilon_q)\bigr)\\
 &\le t\Psi_q(\mu)=G_q(\omega).
 \end{aligned}
\end{equation}
Let \(s_k\downarrow0\). For each \(q\ge1\), \eqref{eq:lift-compensation}
holds with \(s=s_k\) for all sufficiently large \(k\), uniformly in \(\omega\).
Hence, by the continuity of \(G_q\) and \eqref{eq:extension-value},
\[
 \lim_{k\to\infty}\limsup_{\inv_T(X)\ni\omega'\to\omega}
 \bigl(G(\omega')+\hnew_T(X\mid\omega',s_k)\bigr)
 \le\inf_{q\ge1}G_q(\omega)=G(\omega).
\]
This proves \eqref{eq:criterion}.

Let \(\varphi:(Y,\sigma)\to(X,T)\)
be the extension in Theorem~\ref{thm:BD}.
The set \(\Sigma=\varphi^{-1}(X_0)\) is clopen and forward invariant.
By \eqref{eq:factor-zero}, \(\pi=p\circ(\varphi|_\Sigma)\) satisfies
\(\pi(\Sigma)=p(X_0)=M\) and \(\pi\circ(\sigma|_\Sigma)=f\circ\pi\).
Thus \(\pi\) is a symbolic extension of \(f\).

For \(\eta\in\inv_\sigma(Y)\) we have
\[
 \eta(\Sigma)=(\varphi_*\eta)(X_0),\quad
 \pi_*(\eta|_\Sigma)=p_*\big((\varphi_*\eta)|_{X_0}\big).
\]
By uniqueness of the lift in Lemma~\ref{lem:lift}, for every \(\mu\in\inv_f(M)\),
\[
 \varphi_*\eta=\widehat\mu
 \quad\Longleftrightarrow\quad
 \eta(\Sigma)=1\quad\text{and}\quad\pi_*(\eta|_\Sigma)=\mu.
\]
Extension by zero preserves entropy, so \eqref{eq:realization} and \eqref{eq:mixture} imply
\[
 \begin{aligned}
 \max_{\substack{\eta\in\inv_\sigma(\Sigma)\\\pi_*\eta=\mu}} h_\eta(\sigma)
 &=\max_{\substack{\eta\in\inv_\sigma(Y)\\\varphi_*\eta=\widehat\mu}}h_\eta(\sigma)\\
 &=h_{\widehat\mu}(T)+G(\widehat\mu)
 =h_\mu(f)+\Psi(\mu)
 =h_\mu(f)+\frac{\Lambda_f(\mu)}{r-1}.
 \end{aligned}
\]
Taking the supremum over \(\mu\) and applying the variational principle, we obtain
\begin{equation}\label{eq:extension-top}
 \htop(\sigma|_\Sigma)
 =\sup_{\mu\in\inv_f(M)}
   \max_{\substack{\eta\in\inv_\sigma(\Sigma)\\\pi_*\eta=\mu}}h_\eta(\sigma)
 =\sup_{\mu\in\inv_f(M)}
   \left(h_\mu(f)+\frac{\Lambda_f(\mu)}{r-1}\right).
\end{equation}
Combining \eqref{eq:extension-top} with \eqref{eq:elementary}, we conclude that
\[
 \hsex(f)\le\htop(\sigma|_\Sigma)
 \le\htop(f)+\frac{dR(f)}{r-1}
 \le\frac{rd}{r-1}R(f).\qedhere
\]
\end{proof}

If \(f\) is onto, we may assume in Theorem~\ref{thm:main} that
\(\sigma(\Sigma)=\Sigma\). Indeed, given a symbolic extension
\(\pi:(\Sigma,\sigma)\to(M,f)\), let
\[
 \Sigma_\infty=\bigcap_{j\ge0}\sigma^j\Sigma.
\]
Then \(\sigma(\Sigma_\infty)=\Sigma_\infty\) and, by compactness,
\[
 \pi(\Sigma_\infty)=\bigcap_{j\ge0}\pi(\sigma^j\Sigma)
 =\bigcap_{j\ge0}f^j(M)=M.
\]
For every \(\eta\in\inv_\sigma(\Sigma)\) we have
\(\eta(\Sigma_\infty)=\lim_{j\to\infty}\eta(\sigma^j\Sigma)=1\).
Thus restricting \(\pi\) to \(\Sigma_\infty\) preserves the entropy of
every invariant lift and, by the variational principle, the topological
entropy of the extension.

\section{Accumulation of entropy}\label{sec:local}

\subsection{Katok entropy and Newhouse local entropy}
Let \(\lambda\in(0,1)\) be as in Theorem~\ref{thm:accumulation}.
Following Downarowicz~\cite[Definition~6.5.1]{DStr} and
Burguet~\cite[Appendix]{BurInt}, we define the Katok entropy of an
ergodic measure \(\nu\in\inv_f(M)\) at scale \(s>0\) by
\begin{equation}\label{eq:katok-rate}
 K_s(\nu)=\limsup_{n\to\infty}\frac1n\log C_n^\lambda(\nu,s),
\end{equation}
where, for \(0<\alpha<1\), \(C_n^\alpha(\nu,s)\) is the least number of
open Bowen balls \(\mathcal B_n(x,s)\) (Section~\ref{sec:fixed-scale})
whose union has \(\nu\)-measure greater than \(\alpha\).

For fixed \(n\) and \(s\), choose a union \(U\) of \(C_n^\lambda(\nu,s)\)
such balls with \(\nu(U)>\lambda\). Since \(U\) is open, every ergodic
measure \(\nu'\) sufficiently close to \(\nu\) satisfies
\[
 \nu'(U)>\lambda\quad\text{and hence}\quad
 C_n^\lambda(\nu',s)\le C_n^\lambda(\nu,s).
\]
Thus \(C_n^\lambda(\cdot,s)\) is upper semicontinuous and \(K_s\) is Borel
on the space of ergodic measures. The harmonic extension of \(K_s\) to
\(\inv_f(M)\) is
\begin{equation}\label{eq:harmonic-katok}
 K_s(\nu)=\int K_s(\omega)\,d\xi_\nu(\omega),
\end{equation}
where \(\xi_\nu\) is the ergodic decomposition of \(\nu\).

Let \(h\) denote the entropy function \(\nu\mapsto h_\nu(f)\) on
\(\inv_f(M)\). For every ergodic \(\nu\) and \(0<\alpha<1\),
Katok's entropy formula \cite[Theorem~1.1]{Katok}
(see \cite[(2.3)]{VarandasZhao} for continuous maps) reads
\begin{equation}\label{eq:katok-formula}
 h(\nu)=\lim_{t\downarrow0}\limsup_{n\to\infty}
       \frac1n\log C_n^\alpha(\nu,t).
\end{equation}

\begin{lemma}\label{lem:large-cover}
Let \(\nu\in\inv_f(M)\) be ergodic. Fix \(s>0\) and \(0<\alpha<1\).
Suppose that for all sufficiently large \(n\) there is a Borel set
\(E_n\subset M\) with \(\nu(E_n)>\alpha\) which can be covered by \(m_n\)
sets \(A_{n,i}\) such that \(d_n(y,z)<s\) whenever \(y,z\) belong to
the same \(A_{n,i}\). Then
\begin{equation}\label{eq:large-cover}
 h(\nu)\le\limsup_{n\to\infty}\frac1n\log m_n+\hnew_f(M\mid\nu,s).
\end{equation}
\end{lemma}

\begin{proof}
Fix \(t>0\) and a Borel set \(F\) with \(\nu(F)>1-\alpha/2\).
For each nonempty \(D_i=A_{n,i}\cap E_n\cap F\), choose a maximal
\((n,t)\)-separated set \(P_i\subset D_i\). For \(x_i\in P_i\),
\(D_i\subset F\cap\mathcal B_n(x_i,s)\) and hence
\[
 \#P_i\le s_n(F\cap\mathcal B_n(x_i,s),t)\le e^{nH_n(F,s,t)}.
\]
By maximality,
\[
 D_i\subset\{y\in M:\min_{z\in P_i}d_n(y,z)\le t\}
 \subset\bigcup_{z\in P_i}\mathcal B_n(z,2t).
\]
Since the \(D_i\) cover \(E_n\cap F\) and \(\nu(E_n\cap F)>\alpha/2\),
\[
 C_n^{\alpha/2}(\nu,2t)\le\sum_{i:D_i\ne\varnothing}\#P_i
 \le m_n e^{nH_n(F,s,t)}.
\]
It follows from \eqref{eq:katok-formula} that
\[
 \begin{aligned}
 h(\nu)&=\lim_{t\downarrow0}\limsup_{n\to\infty}
          \frac1n\log C_n^{\alpha/2}(\nu,2t)\\
 &\le\limsup_{n\to\infty}\frac1n\log m_n+\lim_{t\downarrow0}H(F,s,t)
 =\limsup_{n\to\infty}\frac1n\log m_n+H(F,s).
 \end{aligned}
\]
For \(1-\alpha/2<\sigma<1\), take the infimum over \(F\) with
\(\nu(F)>\sigma\) and then let \(\sigma\uparrow1\).
By \eqref{eq:new-local} this proves \eqref{eq:large-cover}.
\end{proof}

\begin{proposition}\label{prop:katok}
For every \(\nu\in\inv_f(M)\) and \(s>0\),
\begin{equation}\label{eq:katok-compare}
 0\le h(\nu)-K_s(\nu)\le\hnew_f(M\mid\nu,2s).
\end{equation}
\end{proposition}

\begin{proof}
By \eqref{eq:harmonic-local}, \eqref{eq:harmonic-katok} and the harmonicity
of entropy, we may assume that \(\nu\) is ergodic.
Since \(K_t(\nu)\) is nonincreasing in \(t\), \eqref{eq:katok-formula} implies
\(K_s(\nu)\le\lim_{t\downarrow0}K_t(\nu)=h(\nu)\).

For each \(n\) let \(E_n\) be a union of \(C_n^\lambda(\nu,s)\) open
\(d_n\)-balls of radius \(s\) with \(\nu(E_n)>\lambda\).
As \(d_n(y,z)<2s\) for \(y,z\) in the same ball,
Lemma~\ref{lem:large-cover} with \(\alpha=\lambda\) yields
\[
 h(\nu)\le\limsup_{n\to\infty}\frac1n\log C_n^\lambda(\nu,s)
 +\hnew_f(M\mid\nu,2s)
 =K_s(\nu)+\hnew_f(M\mid\nu,2s).\qedhere
\]
\end{proof}

\subsection{Upper semicontinuous envelopes and transfinite induction}

Let \(s_k\downarrow0\) be as in Theorem~\ref{thm:accumulation}
and put \(\tau_k=h-K_{s_k}\). The sequence \((K_{s_k})\) is nondecreasing.
Fix \(q\ge1\) and let \(\Psi,\Psi_q\) be as in \eqref{eq:psi}.
For \(2s_k\le\varepsilon_q\), \eqref{eq:katok-compare} and
\eqref{eq:compensation} imply that for every \(\nu\in\inv_f(M)\),
\[
 \begin{aligned}
 0\le\tau_{k+1}(\nu)\le\tau_k(\nu)
 &\le\hnew_f(M\mid\nu,2s_k)\\
 &\le\hnew_f(M\mid\nu,\varepsilon_q)
 \le\Psi_q(\nu)-\Psi(\nu).
 \end{aligned}
\]
We denote the upper semicontinuous envelope of \(v:\inv_f(M)\to[0,+\infty]\) by
\[
 \widetilde v(\mu)=\limsup_{\nu\to\mu}v(\nu)
 =\inf_{V\ni\mu}\sup_{\nu\in V}v(\nu),
\]
where \(V\) ranges over the weak\(^*\) neighborhoods of \(\mu\).
Since \(\Psi_q\) is a continuous majorant of \(\Psi+\tau_k\),
\[
 \Psi\le\Psi+\tau_k\le\widetilde{\Psi+\tau_k}\le\widetilde{\Psi_q}=\Psi_q.
\]
By Corollary~\ref{cor:majorants}, \(\Psi_q\to\Psi\) pointwise.
Letting \(k\to\infty\) and then \(q\to\infty\), we obtain
\begin{equation}\label{eq:regular}
 K_{s_k}\uparrow h,\qquad
 \lim_{k\to\infty}\widetilde{\Psi+\tau_k}=\Psi .
\end{equation}

As in Burguet and McGoff~\cite[Definition~3.1]{BurMcG} and
Burguet~\cite[Section~1.1]{BurInt}, we define the transfinite sequence
\((u_\alpha)\) by \(u_0=0\) and
\begin{subequations}
\begin{alignat}{2}
 u_{\alpha+1}&=\lim_{k\to\infty}\widetilde{u_\alpha+\tau_k}
 &\qquad&\text{for every ordinal }\alpha,\label{eq:successor}\\
 u_\alpha&=\widetilde{\sup_{\beta<\alpha}u_\beta}
 &\qquad&\text{for every nonzero limit ordinal }\alpha.\label{eq:limit-ordinal}
\end{alignat}
\end{subequations}

\begin{proof}[Proof of Theorem~\ref{thm:accumulation}]
We adapt the induction of Downarowicz and Maass~\cite[(4.34)--(4.39)]{DM}.
We have \(u_0=0\le\Psi\). If \(u_\alpha\le\Psi\), then
\eqref{eq:successor} and \eqref{eq:regular} imply
\[
 u_{\alpha+1}\le\lim_{k\to\infty}\widetilde{\Psi+\tau_k}=\Psi .
\]
At a nonzero limit ordinal \(\alpha\), the inequalities \(u_\beta\le\Psi\)
for \(\beta<\alpha\) imply, by \eqref{eq:limit-ordinal},
\(u_\alpha\le\widetilde\Psi=\Psi\). Here \(\Psi\) is upper
semicontinuous by \eqref{eq:finite-growth}.

For the sharper bound at finite ordinals we use \eqref{eq:elementary} in the form
\[
 0\le\tau_k\le h\le(r-1)\Psi,\quad \Psi+\tau_k\le r\Psi .
\]
The estimate \(u_n\le(1-r^{-n})\Psi\) is an equality for \(n=0\).
If it holds for \(n\), then
\[
 u_n+\tau_k\le\Psi+\tau_k-r^{-n}\Psi
 \le (1-r^{-(n+1)})(\Psi+\tau_k).
\]
Taking upper semicontinuous envelopes and using
\eqref{eq:successor} and \eqref{eq:regular}, we obtain
\[
 u_{n+1}\le(1-r^{-(n+1)})\lim_{k\to\infty}\widetilde{\Psi+\tau_k}
 =(1-r^{-(n+1)})\Psi
 =\left(\sum_{j=1}^{n+1}r^{-j}\right)\Lambda_f .\qedhere
\]
\end{proof}

\subsection{Entropy loss under a finite partition}

Let \(\pi:(W,S)\to(M,f)\) be a factor map between compact metric systems
and \(\mathcal B\) a finite Borel partition of \(W\).
For \(\rho\in\inv_S(W)\) we write
\[
 \mathcal B^{(n)}=\bigvee_{j=0}^{n-1}S^{-j}\mathcal B,\quad
 h_\rho(S,\mathcal B)
 =\lim_{n\to\infty}\frac1n H_\rho(\mathcal B^{(n)}),
\]
where \(H_\rho\) denotes Shannon entropy.

\begin{corollary}\label{prop:measure}
Let \(q,\kappa,\varepsilon\) be as in Proposition~\ref{prop:local-loss}.
If \(\max_{B\in\mathcal B}\Diam\pi(B)<\varepsilon\), then
for every \(\rho\in\inv_S(W)\), with \(\mu=\pi_*\rho\),
\[
 h_\mu(f)-h_\rho(S,\mathcal B)
 \le \hnew_f(M\mid\mu,\varepsilon)
 \le \kappa\bigl(\Lambda_{f,q}(\mu)-\Lambda_f(\mu)\bigr)
      +\frac{\kappa d+2}{q}.
\]
\end{corollary}

\begin{proof}
By \eqref{eq:new-loss} it remains to bound
\(h_\mu(f)-h_\rho(S,\mathcal B)\) by \(\hnew_f(M\mid\mu,\varepsilon)\).
If \(D=\bigcap_{j=0}^{n-1}S^{-j}B_j\in\mathcal B^{(n)}\),
then \(f^j\pi(D)\subset\pi(B_j)\) for \(0\le j<n\). Thus
\[
 \Diam_{d_n}\overline{\pi(D)}
 =\Diam_{d_n}\pi(D)
 \le\max_{B\in\mathcal B}\Diam\pi(B)<\varepsilon.
\]

Suppose first that \(\rho\) is ergodic and fix \(\gamma>0\).
By the Shannon--McMillan--Breiman theorem, for all sufficiently
large \(n\) there is a subfamily
\(\mathcal D_n\subset\mathcal B^{(n)}\) such that
\[
 \rho\biggl(\bigcup_{D\in\mathcal D_n}D\biggr)>\frac12,
 \qquad
 \#\mathcal D_n\le e^{n(h_\rho(S,\mathcal B)+\gamma)}.
\]
The compact set
\(E_n=\bigcup_{D\in\mathcal D_n}\overline{\pi(D)}\)
satisfies
\[
 \mu(E_n)=\rho(\pi^{-1}E_n)
 \ge\rho\biggl(\bigcup_{D\in\mathcal D_n}D\biggr)>\frac12.
\]
Since \(\mu=\pi_*\rho\) is ergodic, Lemma~\ref{lem:large-cover}
with \(\alpha=1/2\) implies
\[
 \begin{aligned}
 h_\mu(f)
 &\le\limsup_{n\to\infty}\frac1n\log\#\mathcal D_n
       +\hnew_f(M\mid\mu,\varepsilon)\\
 &\le h_\rho(S,\mathcal B)+\gamma
       +\hnew_f(M\mid\mu,\varepsilon).
 \end{aligned}
\]
Letting \(\gamma\downarrow0\) proves the claim for ergodic \(\rho\).

For arbitrary \(\rho\), let \(\xi_\rho\) be its ergodic
decomposition. Since \(\xi_\mu=(\pi_*)_*\xi_\rho\),
the ergodic decomposition formulas for entropy and partition
entropy, together with \eqref{eq:harmonic-local}, yield
\[
 \begin{aligned}[b]
 h_\mu(f)-h_\rho(S,\mathcal B)
 &=\int\bigl(h_{\pi_*\omega}(f)-h_\omega(S,\mathcal B)\bigr)
       \,d\xi_\rho(\omega)\\
 &\le\int\hnew_f(M\mid\pi_*\omega,\varepsilon)
       \,d\xi_\rho(\omega)\\
 &=\hnew_f(M\mid\mu,\varepsilon).
 \end{aligned}\qedhere
\]
\end{proof}

\appendix
\section{A covering estimate for polynomial images}\label{sec:semialgebraic}

We prove Lemma~\ref{lem:tube}. In \eqref{eq:selected-cover} the dimension
\(p=d\lceil n/h\rceil\) grows with \(n\). For fixed \(h\),
\[
 \lim_{n\to\infty}\frac{C_2p}{n}=\frac{C_2d}{h},\qquad
 \lim_{n\to\infty}\frac{p\log p}{n}=\infty.
\]
At scale \(\rho_s\) in \eqref{eq:scales}, put
\(h_s=\lfloor c\zeta_s\rfloor\) and \(p_s=d\lceil n/h_s\rceil\),
where \(c\) is chosen as in the proof of Proposition~\ref{prop:one}.
Since \(c\zeta_0\ge2\), for every \(N\ge1\),
\[
 \frac{C_2}{n}\sum_{s=0}^{N-1}p_s
 \le\frac{C_2dN}{n}+\frac{2C_2d}{c}\sum_{s=0}^{N-1}\frac1{\zeta_s}
 \le\frac{C_2dN}{n}+\frac{2C_2d(1+\beta)}{c\beta\zeta_0}.
\]
In particular,
\[
 \sup_{N\ge1}\limsup_{n\to\infty}\frac{C_2}{n}\sum_{s=0}^{N-1}p_s
 \le\frac{2C_2d(1+\beta)}{c\beta\zeta_0}.
\]

In \eqref{eq:band-maps} we have \(dF=J_x\,dx\) wherever \(Dx\) is
invertible. We first prove the covering estimate under the more general
hypothesis \(dF=G\,dx\) on a smooth manifold. In Section~\ref{sec:equations}
we express the singular value condition in \eqref{eq:band-conditions}
using \(O_d(p)\) auxiliary variables and \(O_d(p)\) polynomial constraints
of bounded degree.

\subsection{From projection volumes to covering numbers}
Write \(b_0(Y)\) for the number of connected components of \(Y\)
and \(\vol_i\) for Lebesgue measure on \(\R^i\), with \(\vol_0(\{0\})=1\).
We use \(\mathcal N_\delta\) as in \eqref{eq:cube-cover}.

Fix \(C_0>0\) and a positive integer \(m\). Let \(n,p,q,k,\ell,s\) be
nonnegative integers with \(p\ge1\), \(k\le p\) and
\(\max\{n,q,\ell,s\}\le C_0p\).
Let \(\mathcal E:\R^n\to\R^\ell\) and \(g=(g_1,\ldots,g_s):\R^n\to\R^s\)
be polynomial maps of degree at most \(m\). Assume that
\[
 K=\{z\in\R^n:\mathcal E(z)=0,\ g_j(z)\ge0\text{ for }1\le j\le s\}
\]
is compact. Let \(U\) be an open neighborhood of \(K\) such that
\(D\mathcal E\) has rank \(\ell\) on \(Z=U\cap\mathcal E^{-1}(0)\).

\begin{lemma}\label{lem:general}
With \(K,Z\) as above, let \(x:\R^n\to\R^p\) and \(F:\R^n\to\R^q\) be polynomial maps
of degree at most \(m\). Suppose that on a neighborhood \(V\) of \(K\) in \(Z\)
there is a continuous map \(G:V\to\R^{q\times p}\) such that,
for every \(z\in V\),
\begin{equation}\label{eq:general-differential}
 dF_z=G(z)\,dx_z\quad\text{on }T_zZ.
\end{equation}
Let \(R,\eta,\tau>0\) be such that for every \(z\in K\),
\begin{equation}\label{eq:general-bounds}
\|x(z)\|_\infty\le R,\quad \|F(z)\|_\infty\le\eta,\quad
\#\{j:\sigma_j(G(z))\ge\tau\}\ge p-k.
\end{equation}
Then for \(\eta/\tau\le\delta\le R\),
\[
 \mathcal N_\delta(x(K))\le\exp(Cp)(R/\delta)^k,
\]
where \(C\) depends only on \(C_0\) and \(m\).
\end{lemma}

Yomdin and Comte~\cite[Theorem~3.5 and Proposition~5.6]{YC} bound
covering numbers in terms of the numbers of connected components of
affine sections. Averaging over translates of a cubical grid leads to
a sum over coordinate projections \(\pi:\R^p\to\R^i\)
(see \eqref{eq:grid-average}). For \(i\le k\) the inclusion
\(x(K)\subset[-R,R]^p\) suffices. For \(i>k\) we use the following
estimate, proved in Section~\ref{sec:volumes}.

\begin{lemma}\label{lem:projvol}
Under the hypotheses of Lemma~\ref{lem:general}, let \(S=x(K)\). For every coordinate projection \(\pi:\R^p\to\R^i\) with \(k<i\le p\), we have
\begin{equation}\label{eq:projvol}
\vol_i(\pi(S))\le \exp(C_{\mathrm{vol}}p)R^k(\eta/\tau)^{i-k},
\end{equation}
where \(C_{\mathrm{vol}}\) depends only on \(C_0\) and \(m\).
\end{lemma}

\begin{proof}[Proof of Lemma~\ref{lem:general}]
Let \(S=x(K)\). If \(S=\varnothing\) or \(n=0\), then
\(\mathcal N_\delta(S)\le1\). We may therefore assume \(S\ne\varnothing\)
and \(n\ge1\).

For \(t\in[0,\delta)^p\), let
\[
 \mathcal Q(t)=\{t+\delta a+[0,\delta]^p:a\in\mathbb Z^p\},\qquad
 \mathcal Q_S(t)=\{Q\in\mathcal Q(t):Q\cap S\ne\varnothing\}.
\]
For each \(Q\in\mathcal Q_S(t)\), choose a face \(H_Q\) of least
dimension meeting \(S\), allowing \(H_Q=Q\)
(cf.~\cite[proof of Theorem~1]{FY}).
For an affine coordinate plane \(P\) of codimension \(i\), put
\[
 \mathcal F_P=\{H_Q:Q\in\mathcal Q_S(t),\ \operatorname{aff}(H_Q)=P\}.
\]
No proper face of \(H\in\mathcal F_P\) meets \(S\), so
\(S\cap\partial_P H=\varnothing\). Thus the sets \(S\cap H=S\cap\operatorname{int}_P H\), \(H\in\mathcal F_P\),
are pairwise disjoint nonempty clopen subsets of \(S\cap P\).
Each therefore contains a connected component of \(S\cap P\).
Since each such face belongs to \(2^i\) grid cubes,
\begin{equation}\label{eq:cubes-per-slice}
 \#\{Q\in\mathcal Q_S(t):\operatorname{aff}(H_Q)=P\}
 \le 2^i\,\#\mathcal F_P\le 2^i b_0(S\cap P).
\end{equation}

Let \(\pi:\R^p\to\R^i\) be a coordinate projection. For \(P=\pi^{-1}(y)\)
with \(y\in\R^i\), consider
\[
 Y_y=\{(z,w)\in\R^{n+s}:\mathcal E(z)=0,\ \pi(x(z))=y,\
                  g_j(z)=w_j^2\text{ for }1\le j\le s\}.
\]
The polynomial map \((z,w)\mapsto x(z)\) sends the real algebraic set
\(Y_y\) onto \(S\cap P\). The equations defining \(Y_y\)
have degree at most \(m'=\max\{m,2\}\). By Milnor's
theorem~\cite[Theorem~2]{Milnor} and \(n+s\le 2C_0p\), we have
\begin{equation}\label{eq:components}
 b_0(S\cap\pi^{-1}(y))\le b_0(Y_y)\le m'(2m'-1)^{n+s-1}
 \le (2m')^{n+s}\le e^{C_1p},
\end{equation}
where \(C_1=2C_0\log(2m')\).

For \(I\subset\{1,\ldots,p\}\), let \(i=|I|\) and
\(\pi_I(u)=(u_j)_{j\in I}\). The number of planes
\(\pi_I^{-1}(\pi_I(t)+\delta a)\), \(a\in\mathbb Z^i\), meeting \(S\) is
\[
 N_I(t)=\#\{a\in\mathbb Z^i:\pi_I(t)+\delta a\in\pi_I(S)\}
 =\sum_{a\in\mathbb Z^i}\mathbf1_{\pi_I(S)}(\pi_I(t)+\delta a).
\]
For each \(Q\in\mathcal Q_S(t)\) there is a unique pair \((I,a)\)
such that \(\operatorname{aff}(H_Q)=\pi_I^{-1}(\pi_I(t)+\delta a)\).
Summing \eqref{eq:cubes-per-slice} and applying \eqref{eq:components},
we obtain
\[
 \mathcal N_\delta(S)\le\#\mathcal Q_S(t)
 \le e^{C_1p}\sum_I 2^{|I|}N_I(t).
\]
Averaging \(N_I(t)\) over \(t\in[0,\delta)^p\) with respect to normalized
Lebesgue measure, we find
\begin{equation}\label{eq:plane-mean}
 \mathbb E_t N_I(t)=\delta^{-i}\sum_{a\in\mathbb Z^i}
 \int_{\delta a+[0,\delta)^i}\mathbf1_{\pi_I(S)}(y)\,dy
 =\delta^{-i}\vol_i(\pi_I(S)).
\end{equation}
For \(I=\varnothing\) we have \(N_I(t)=\vol_0(\pi_I(S))=1\).
Hence by \eqref{eq:plane-mean},
\begin{equation}\label{eq:grid-average}
\mathcal N_\delta(S)
\le \exp(C_1p)\sum_{I\subset\{1,\ldots,p\}}
 2^{|I|}\delta^{-|I|}\vol_{|I|}(\pi_I(S)).
\end{equation}

For \(i=|I|\), the inclusion \(S\subset[-R,R]^p\) and
Lemma~\ref{lem:projvol} yield
\[
 \delta^{-i}\vol_i(\pi_I(S))\le
 \begin{cases}
 (2R/\delta)^i,&0\le i\le k,\\
 e^{C_{\mathrm{vol}}p}(R/\delta)^k\bigl(\eta/(\tau\delta)\bigr)^{i-k},&k<i\le p.
 \end{cases}
\]
Since \(\eta/(\tau\delta)\le1\le R/\delta\), each bound is at most
\(2^i e^{C_{\mathrm{vol}}p}(R/\delta)^k\). Thus \eqref{eq:grid-average} yields
\[
\mathcal N_\delta(S)
 \le \exp((C_1+C_{\mathrm{vol}})p)(R/\delta)^k
       \sum_{I\subset\{1,\ldots,p\}}4^{|I|}
 =\exp((C_1+C_{\mathrm{vol}})p)5^p(R/\delta)^k.
\]
This proves the lemma with \(C=C_1+C_{\mathrm{vol}}+\log 5\).
\end{proof}

\subsection{Volumes of coordinate projections}\label{sec:volumes}
Let \(N\) be an \(i\)-dimensional Riemannian manifold. For a smooth map
\(B:N\to\R^a\), \(a\ge i\), write \(\Jac_i B(\zeta)=\|\wedge^i dB_\zeta\|\).
Let \(x:N\to\R^p\) and \(F:N\to\R^q\) be smooth.
For \(I\subset\{1,\ldots,p\}\) and \(L\subset\{1,\ldots,q\}\), write
\[
 (x_I,F_L)=\big((x_a)_{a\in I},(F_b)_{b\in L}\big).
\]
To obtain the factor \((\eta/\tau)^{i-k}\) in \eqref{eq:projvol}, we compare
\(\Jac_i x\) with the Jacobians of the maps \((x_I,F_L)\) for
\(|I|=k\) and \(|L|=i-k\).

\begin{lemma}\label{lem:mixed}
Let \(0\le k<i\le p\) and \(p-k\le q\). Suppose that at \(\zeta\in N\)
we have \(dF_\zeta=G\,dx_\zeta\) for some \(G\in\R^{q\times p}\)
with \(\sigma_{p-k}(G)\ge\tau_0>0\). Then
\[
 \tau_0^{i-k}\Jac_i x(\zeta)
 \le\Biggl(\sum_{\substack{|I|=k\\ |L|=i-k}}
       \bigl(\Jac_i(x_I,F_L)(\zeta)\bigr)^2\Biggr)^{1/2}.
\]
\end{lemma}

\begin{proof}
Let \(W=dx_\zeta(T_\zeta N)\). We may assume that \(\dim W=i\), since
otherwise \(\Jac_i x(\zeta)=0\). For \(t>0\) we apply the Cauchy--Binet
formula to \(d(x,\sqrt t\,F)_\zeta\) and obtain
\begin{equation}\label{eq:mixed-minors}
 \begin{aligned}
 \bigl(\Jac_i(x,\sqrt t\,F)(\zeta)\bigr)^2
 &=\sum_{|I|+|L|=i}\bigl(\Jac_i(x_I,\sqrt t\,F_L)(\zeta)\bigr)^2\\
 &=\sum_{j=0}^i t^j\sum_{\substack{|I|=i-j\\ |L|=j}}
   \bigl(\Jac_i(x_I,F_L)(\zeta)\bigr)^2.
 \end{aligned}
\end{equation}
Define \(A_t:W\to\R^{p+q}\) by \(A_t v=(v,\sqrt t\,Gv)\).
Since \(dF_\zeta=G\,dx_\zeta\),
\[
 d(x,\sqrt t\,F)_\zeta=A_t\circ dx_\zeta.
\]
Choose an orthonormal basis \(e_1,\ldots,e_i\) of \(W\) such that
\(\langle Ge_j,Ge_\ell\rangle=\lambda_j\delta_{j\ell}\) with
\(\lambda_1\ge\cdots\ge\lambda_i\ge0\). Then \(A_t e_1,\ldots,A_t e_i\)
are mutually orthogonal and hence
\begin{equation}\label{eq:gram-product}
 \begin{aligned}
 \bigl(\Jac_i(x,\sqrt t\,F)(\zeta)\bigr)^2
 &=(\Jac_i x(\zeta))^2\prod_{j=1}^i\|A_t e_j\|^2\\
 &=(\Jac_i x(\zeta))^2\prod_{j=1}^i(1+t\lambda_j).
 \end{aligned}
\end{equation}

Let \(E\) be the spectral subspace of \(G^*G\) for \([\tau_0^2,\infty)\).
Since \(\dim E\ge p-k\) and \(\dim W=i\),
\(\dim(W\cap E)\ge i-k\). Hence by the min--max principle,
\[
 \lambda_{i-k}\ge
 \min_{\substack{v\in W\cap E\\\|v\|=1}}\|Gv\|^2\ge\tau_0^2.
\]
Comparing the coefficients of \(t^{i-k}\) in \eqref{eq:mixed-minors}
and \eqref{eq:gram-product}, we obtain
\[
 \sum_{\substack{|I|=k\\ |L|=i-k}}\bigl(\Jac_i(x_I,F_L)(\zeta)\bigr)^2
 \ge(\Jac_i x(\zeta))^2\prod_{j=1}^{i-k}\lambda_j
 \ge\tau_0^{2(i-k)}(\Jac_i x(\zeta))^2.\qedhere
\]
\end{proof}

In Lemma~\ref{lem:projvol} we may have \(\dim Z>i\).
For each \(A=\pi\circ x\) we shall integrate the inequality of
Lemma~\ref{lem:mixed} on a single \(i\)-dimensional manifold,
independent of \(I\) and \(L\). Its construction is given in
Section~\ref{sec:fibers}.

\begin{lemma}\label{lem:sections}
Let \(K,Z,U\) be as in Lemma~\ref{lem:general} and let \(O\subset U\)
be an open neighborhood of \(K\). Fix \(1\le i\le p\) and a polynomial
map \(A:\R^n\to\R^i\) of degree at most \(m\).
\nopagebreak

There exist a compact set \(K'\) with \(K\subset K'\subset O\cap Z\),
an \(i\)-dimensional Riemannian manifold \(\mathcal C\), possibly empty,
and a smooth map \(\rho:\mathcal C\to Z\) with \(\rho(\mathcal C)\subset K'\)
such that the functional
\(\mathcal I(B)=\int_{\mathcal C}\Jac_i(B\circ\rho)\,d\mathcal H^i\) satisfies
\begin{equation}\label{eq:area-bounds}
 \vol_i(A(K))\le\mathcal I(A),\qquad
 \mathcal I(B)\le e^{C_4p}\vol_i(B(K'))
\end{equation}
for every polynomial map \(B:\R^n\to\R^i\) of degree at most \(m\).
Here \(C_4\) depends only on \(C_0,m\) and \(\mathcal H^i\) is normalized
to agree with Riemannian volume.
\end{lemma}

\begin{proof}[Proof of Lemma~\ref{lem:projvol}]
Fix a coordinate projection \(\pi:\R^p\to\R^i\) with \(k<i\le p\)
and put \(A=\pi\circ x\). We may assume \(K\ne\varnothing\).
Then \eqref{eq:general-bounds} implies \(p-k\le q\) and
\(\sigma_{p-k}(G(z))\ge\tau\) for \(z\in K\).
By continuity we can choose an open set \(O\subset U\) with
\(K\subset O\cap Z\subset V\) such that for all \(z\in O\cap Z\),
\begin{equation}\label{eq:neighborhood-bounds}
 \|x(z)\|_\infty\le2R,\quad \|F(z)\|_\infty\le2\eta,\quad
 \sigma_{p-k}(G(z))\ge\tau/2.
\end{equation}
Let \(K',\mathcal C,\rho\) be given by Lemma~\ref{lem:sections} for \(A\) and \(O\).
For \(|I|=k\) and \(|L|=i-k\), put \(B_{I,L}=(x_I,F_L)\).
Since \(K'\subset O\cap Z\), \eqref{eq:neighborhood-bounds} implies
\begin{equation}\label{eq:mixed-box}
 B_{I,L}(K')\subset[-2R,2R]^k\times[-2\eta,2\eta]^{i-k},\quad
 \vol_i(B_{I,L}(K'))\le(4R)^k(4\eta)^{i-k}.
\end{equation}

For \(\zeta\in\mathcal C\) and \(z=\rho(\zeta)\), we have
\(d\rho_\zeta(T_\zeta\mathcal C)\subset T_zZ\). Thus \eqref{eq:general-differential} implies
\[
 d(F\circ\rho)_\zeta
 =dF_z\circ d\rho_\zeta=G(z)\,dx_z\circ d\rho_\zeta
 =G(z)\,d(x\circ\rho)_\zeta.
\]
By \eqref{eq:neighborhood-bounds}, Lemma~\ref{lem:mixed} applies to
\(x\circ\rho\) and \(F\circ\rho\) with \(\tau_0=\tau/2\).
Since \(A=\pi\circ x\) and \(\|\wedge^i\pi\|=1\),
\[
 \begin{aligned}
 (\tau/2)^{i-k}\Jac_i(A\circ\rho)
 &\le(\tau/2)^{i-k}\Jac_i(x\circ\rho)\\
 &\le\biggl(\sum_{I,L}\bigl(\Jac_i(B_{I,L}\circ\rho)\bigr)^2\biggr)^{1/2}
 \le\sum_{I,L}\Jac_i(B_{I,L}\circ\rho).
 \end{aligned}
\]
Integrating over \(\mathcal C\) and using \eqref{eq:area-bounds}
and \eqref{eq:mixed-box}, we find
\[
 \begin{aligned}
 \vol_i(\pi(S))=\vol_i(A(K))&\le\mathcal I(A)
 \le (2/\tau)^{i-k}\sum_{I,L}\mathcal I(B_{I,L})\\
 &\le (2/\tau)^{i-k}e^{C_4p}\sum_{I,L}\vol_i(B_{I,L}(K'))\\
 &\le \binom pk\binom q{i-k}(2/\tau)^{i-k}e^{C_4p}(4R)^k(4\eta)^{i-k}\\
 & \le e^{C_{\mathrm{vol}}p}R^k(\eta/\tau)^{i-k}.
 \end{aligned}
\]
Since \(\binom pk\binom q{i-k}2^{i-k}4^i\le2^{p+q+3i}\le2^{(C_0+4)p}\),
we may take \(C_{\mathrm{vol}}=C_4+(C_0+4)\log 2\).
\end{proof}

\subsection{Minimization on polynomial fibers}\label{sec:fibers}

\begin{proof}[Proof of Lemma~\ref{lem:sections}]
If \(K=\varnothing\) or \(n-\ell<i\), take \(K'=K\) and
\(\mathcal C=\varnothing\). In the second case \(\vol_i(A(K))=0\)
by Sard's theorem applied to \(A|_Z\). Assume henceforth that
\(K\ne\varnothing\) and \(n-\ell\ge i\).

Choose \(R_*>\max_{z\in K}\|z\|\) and set
\(\bar g(z)=(g(z),R_*^2-\|z\|^2)\). For \(a=s+1\) and \(\lambda\in\R^a\), put
\[
 K(\lambda)=\{z:\mathcal E(z)=0,\ \bar g(z)\ge\lambda\}.
\]
For \(\mathbf1=(1,\ldots,1)\) and \(\lambda\in(-\epsilon,0)^a\),
\[
 K=K(0)\subset K(\lambda)\subset K(-\epsilon\mathbf1)
 \subset\overline B\bigl(0,\sqrt{R_*^2+\epsilon}\bigr).
\]
As \(K(-\epsilon\mathbf1)\downarrow K\), compactness implies that
\(K(-\epsilon\mathbf1)\subset O\) for some \(\epsilon>0\).

Let \(H(z,u)=\bar g(z)-(u_j^2)_{j=1}^a\). By Sard's theorem we may choose
a regular value \(\lambda\in(-\epsilon,0)^a\) of \(H|_{Z\times\R^a}\).
Put \(K'=K(\lambda)\), \(N=n+a\) and \(L=\ell+a\).
For \(w=(z,u)\in\R^N\), define
\[
 P(w)=(\mathcal E(z),H(z,u)-\lambda)\in\R^L,\quad W=P^{-1}(0).
\]
The projection of \(W\) onto the \(z\)-coordinates is \(K'\subset O\cap Z\).
The equations \(u_j^2=\bar g_j(z)-\lambda_j\) bound \(u\), so \(W\) is compact.
At \(w=(z,u)\in W\), the kernel of \((v,v')\mapsto D\mathcal E(z)v\)
is \(T_zZ\times\R^a\). Since \(\lambda\) is a regular value of
\(H|_{Z\times\R^a}\),
\[
 \operatorname{rank}DP(w)
 =\ell+\operatorname{rank}\big(DH(w)|_{T_zZ\times\R^a}\big)
 =\ell+a=L.
\]
Thus \(W\) is a smooth manifold of dimension \(N-L=n-\ell\).

Put \(\widehat A(w)=A(z)\). To minimize a linear function on the fibers
of \(\widehat A|_W\), consider
\[
 \Theta:\R^N\times\R^{L+i}\to\R^N,\quad
 \Theta(w,\xi)=D(P,\widehat A)(w)^{\mathsf T}\xi.
\]
By Sard's theorem there is a regular value \(c\in\R^N\) of
\(\Theta|_{W\times\R^{L+i}}\). Fix such a \(c\) and put
\begin{equation}\label{eq:multiplier-manifold}
 \mathcal C=\{(w,\xi):P(w)=0,\ \Theta(w,\xi)=c\},
 \quad \rho(w,\xi)=z.
\end{equation}
Then \(\rho(\mathcal C)\subset K'\) and \(\mathcal C\), if nonempty,
is a smooth manifold of dimension \((N-L)+(L+i)-N=i\).
We use the induced metric on \(\mathcal C\).

For each polynomial map \(B:\R^n\to\R^i\) of degree at most \(m\), put
\(N_B(y)=\#(B\circ\rho)^{-1}(y)\).
We apply the area formula~\cite[p.~83]{YC} to \(B\circ\rho\) on the compact
sets \(\mathcal C\cap\overline B(0,R)\). Letting \(R\to\infty\), we obtain
by monotone convergence
\[
 \mathcal I(B)=\int_{\mathcal C}\Jac_i(B\circ\rho)\,d\mathcal H^i
 =\int_{B(K')}N_B(y)\,dy.
\]

Let \(y\in A(K')=\widehat A(W)\) be a regular value of \(\widehat A|_W\).
The linear function \(v\mapsto c\cdot v\) attains its minimum on
the compact fiber \(W\cap\widehat A^{-1}(y)\) at some \(w=(z,u)\).
Since \(T_wW=\ker DP(w)\),
\[
 \operatorname{rank}D(P,\widehat A)(w)
 =L+\operatorname{rank}\bigl(D\widehat A(w)|_{T_wW}\bigr)=L+i.
\]
By the Lagrange multiplier theorem,
\(\Theta(w,\xi)=D(P,\widehat A)(w)^{\mathsf T}\xi=c\)
for some \(\xi\in\R^{L+i}\). Thus \((w,\xi)\in\mathcal C\) and
\((A\circ\rho)(w,\xi)=A(z)=y\), so \(N_A(y)\ge1\).
Since the critical values of \(\widehat A|_W\) form a set of measure zero
by Sard's theorem, we obtain
\[
 \mathcal I(A)=\int_{A(K')}N_A(y)\,dy
 \ge\vol_i(A(K'))\ge\vol_i(A(K)).
\]

For any polynomial map \(B:\R^n\to\R^i\) of degree at most \(m\),
\eqref{eq:multiplier-manifold} gives
\[
 (B\circ\rho)^{-1}(y)=\{(w,\xi):P(w)=0,\ \Theta(w,\xi)=c,\ B(z)=y\}.
\]
Only the last equation depends on \(B\). The fiber is a real algebraic set in
\(\R^D\), where
\[
 D=N+L+i=n+\ell+2s+2+i\le(4C_0+3)p.
\]
The equations have degree at most \(m'=\max\{m,2\}\), since
\(\deg\Theta\le(m'-1)+1\). Since \(\dim\mathcal C=i\), the fiber over any regular
value \(y\) of \(B\circ\rho\) is discrete. Milnor's bound~\cite[Theorem~2]{Milnor} yields
\begin{equation}\label{eq:multiplicities}
 N_B(y)=b_0\bigl((B\circ\rho)^{-1}(y)\bigr)\le m'(2m'-1)^{D-1}\le(2m')^D.
\end{equation}
By Sard's theorem, \eqref{eq:multiplicities} holds for almost every \(y\in\R^i\).
Thus, with \(C_4=(4C_0+3)\log(2m')\),
\[
 \mathcal I(B)=\int_{B(K')}N_B(y)\,dy
 \le (2m')^D\vol_i(B(K'))\le e^{C_4p}\vol_i(B(K')).\qedhere
\]
\end{proof}

\subsection{Polynomial equations for the singular value condition}\label{sec:equations}

\begin{proof}[Proof of Lemma~\ref{lem:tube}]
Let \(p=db\) and let \(x,F\) be as in \eqref{eq:band-maps}. Fix \(\eta/\tau\le\delta\le R\). If \(k=p\), then \(x(E)\subset[-R,R]^p\) by \eqref{eq:band-conditions}, so
\[
 \mathcal N_\delta(x(E))\le\mathcal N_\delta([-R,R]^p)
 \le\lceil 2R/\delta\rceil^p\le(3R/\delta)^p.
\]
This includes the case \(b=1\).

Suppose \(k<p\). Then \(1\le p-k\le p-d\), and the last condition
in \eqref{eq:band-conditions} reads \(\sigma_{p-k}(J_x(v))>\tau\).
We express this inequality in terms of the signs of the pivots in
a banded factorization of \(J_x(v)J_x(v)^{\mathsf T}-t^2I_{p-d}\)
for a suitable \(t>\tau\).

\smallskip
\noindent\emph{Banded factorization.}
For each \(1\le i\le b\), introduce a matrix \(B_i\in\R^{d\times d}\)
to represent \(DA_i(v_i)^{-1}\) by the polynomial equations
\begin{equation}\label{eq:block-inverses}
 DA_i(v_i)B_i=I_d.
\end{equation}
Put \(G=DF(v)\operatorname{diag}(B_1,\ldots,B_b)\).
On the solution set of \eqref{eq:block-inverses} we have \(G=J_x(v)\).
By \eqref{eq:band-maps}, for \(u=(u_1,\ldots,u_b)\in(\R^d)^b\) and \(1\le i<b\),
\[
 (Gu)_i=DH_i(v_i)B_i u_i-B_{i+1}u_{i+1}.
\]
Thus \(G\) is block bidiagonal and \(Q(t)=GG^{\mathsf T}-t^2I_{p-d}\)
is block tridiagonal. Put \(w=2d-1\). Since each block has order \(d\),
\(Q_{ac}(t)=0\) for \(|a-c|>w\).
If \(t>\tau\) and \(Q(t)\) admits a factorization
\begin{equation}\label{eq:band-factorization}
 Q(t)=LDL^{\mathsf T},\quad L_{ij}=0\quad\text{if }i>j+w,
\end{equation}
with \(L\) unit lower triangular and \(D\) nonsingular diagonal,
then Sylvester's law of inertia gives
\begin{equation}\label{eq:inertia}
 \#\{j:D_{jj}>0\}=\#\{j:\sigma_j(G)>t\}.
\end{equation}

Suppose that \(\sigma_{p-k}(G)>\tau\). Put \(\Delta_0(t)=1\). For \(1\le j\le p-d\),
the leading principal minor of order \(j\) of \(Q(t)\),
\[
 \Delta_j(t)=\det\bigl((Q_{ac}(0))_{1\le a,c\le j}-t^2 I_j\bigr),
\]
has degree \(2j\) in \(t\). We may therefore choose \(t\) such that
\begin{equation}\label{eq:pivot-level}
 \tau<t<\min\{2\tau,\sigma_{p-k}(G)\},\quad
 \prod_{j=1}^{p-d}\Delta_j(t)\ne0.
\end{equation}
For this \(t\), Gaussian elimination without pivoting yields
\begin{equation}\label{eq:pivots}
 Q(t)=LDL^{\mathsf T},\quad
 D_{jj}=\frac{\Delta_j(t)}{\Delta_{j-1}(t)}\ne0
 \quad\text{for }1\le j\le p-d.
\end{equation}
Since \(L^{-\mathsf T}D^{-1}\) is upper triangular,
\(L=Q(t)L^{-\mathsf T}D^{-1}\) has lower bandwidth at most \(w\).
By~\eqref{eq:inertia} and \(t<\sigma_{p-k}(G)\), at least \(p-k\) pivots are positive.

\smallskip
\noindent\emph{The equations and their rank.}
Since \(\deg_t\Delta_j=2j\), we impose \eqref{eq:band-factorization}
directly, with the free entries of \(L\) and \(D\) as unknowns.
Let \(L\) be unit lower triangular with \(L_{ij}=0\) for \(i>j+w\)
and let \(D\) be diagonal. Right multiplication of \(L\) by the upper
triangular matrix \(DL^{\mathsf T}\) likewise preserves the zeros below
the band. For \(1\le j\le p-d\), put
\[
 a_j=\min\{w,p-d-j\},\quad L_j=(L_{ij})_{j<i\le j+a_j}.
\]
By symmetry it suffices to impose \((LDL^{\mathsf T})_{ij}=Q_{ij}(t)\)
for \(j\le i\le j+a_j\) in each column \(j\).

Ordering the entries of each \(B_i\) by columns, put
\[
 \xi=\bigl(B_1,\ldots,B_b,(D_{jj},L_j)_{j=1}^{p-d}\bigr)\in\R^\ell,
 \quad z=(v,t,\xi).
\]
Since \(1+a_j\le2d\), we have
\[
 \ell=bd^2+\sum_{j=1}^{p-d}(1+a_j)\le dp+2d(p-d)\le3dp.
\]
Regard \(x,F,G\) as polynomial maps of \(z\). With the scalar equations
ordered as in \(\xi\), write \(\mathcal E(z)=0\) for the system
\[
 \begin{alignedat}{2}
 DA_i(v_i)B_i-I_d&=0 &\quad&\text{for }1\le i\le b,\\
 L_{ij}D_{jj}+\sum_{s<j}L_{is}D_{ss}L_{js}-Q_{ij}(t)&=0
 &\quad&\text{for }1\le j\le p-d,\ j\le i\le j+a_j.
 \end{alignedat}
\]
Since \(DA_i(v_i)B_i\)
and \(G\) have degree at most \(m\), \(\deg Q\le2m\) and
\(\deg\mathcal E\le\max\{2m,3\}\).

In the equations for column \(j\), the sum over \(s<j\) involves only
earlier columns of \(L\) and \(D\), and \(Q(t)\) depends only on
\(v,t,B_1,\ldots,B_b\). Since \(L_{jj}=1\), \(D_\xi\mathcal E\) is block
lower triangular with diagonal blocks
\[
 DA_i(v_i)\quad\text{for each column of }B_i,\qquad
 \frac{\partial(D_{jj},D_{jj}L_j)}{\partial(D_{jj},L_j)}
 =\begin{pmatrix}1&0\\ L_j&D_{jj}I_{a_j}\end{pmatrix}.
\]
For \(a_j=0\) the latter block is \((1)\).

Let \(U=\{z:D_{jj}\ne0\text{ for }1\le j\le p-d\}\) and
\(Z=U\cap\mathcal E^{-1}(0)\). On \(Z\), \eqref{eq:block-inverses}
implies \(B_i=DA_i(v_i)^{-1}\). Thus
\begin{equation}\label{eq:band-rank}
 \det D_\xi\mathcal E
 =\prod_{i=1}^b(\det DA_i(v_i))^d\prod_{j=1}^{p-d}D_{jj}^{a_j}\ne0.
\end{equation}
By the implicit function theorem, \((v,t)\) are local coordinates on \(Z\).
Since \(x\) depends only on \(v\), we have \(dx=\operatorname{diag}(DA_i(v_i))\,dv\). Thus, by \eqref{eq:block-inverses},
\begin{equation}\label{eq:band-differential}
 G\,dx=DF(v)\operatorname{diag}(B_i DA_i(v_i))\,dv=DF(v)\,dv=dF.
\end{equation}

\smallskip
\noindent\emph{Compact sets and their covers.}
Put
\[
 \mathcal S_k=\{\omega\in\{-1,1\}^{p-d}:\#\{j:\omega_j=1\}\ge p-k\}.
\]
For \(z=(v,t,\xi)\in Z\) with \(t>\tau\), \eqref{eq:inertia} implies
\[
 \sigma_{p-k}(G(z))>t
 \quad\Longleftrightarrow\quad
 (\operatorname{sgn}D_{jj})_{j=1}^{p-d}\in\mathcal S_k.
\]
For \(\omega\in\mathcal S_k\) and each integer \(N\ge1\), let \(K_N^\omega\)
be the set of solutions of \(\mathcal E(z)=0\) satisfying
\begin{equation}\label{eq:pivot-constraints}
\begin{gathered}
 \|x(v)\|_\infty\le R,\quad \|F(v)\|_\infty\le\eta,\quad
 \|(v,\xi)\|_\infty\le N,\\
 \tau+N^{-1}\le t\le2\tau-N^{-1},\qquad
 \omega_jD_{jj}\ge N^{-1}\quad\text{for }1\le j\le p-d.
\end{gathered}
\end{equation}
Each \(K_N^\omega\) is closed and bounded. Since \(|D_{jj}|\ge N^{-1}\)
on \(K_N^\omega\), we have \(K_N^\omega\subset Z\).

Fix \(v\in E\) and set \(B_i=DA_i(v_i)^{-1}\).
By \eqref{eq:band-conditions}, \(\sigma_{p-k}(G)=\sigma_{p-k}(J_x(v))>\tau\).
Choose \(t\) as in \eqref{eq:pivot-level} and \(L,D\) by \eqref{eq:pivots}.
Then \(\omega=(\operatorname{sgn}D_{jj})_j\in\mathcal S_k\).
Since \(\tau<t<2\tau\) and all pivots are nonzero, we may choose
\(N=N(v)\) so large that
\[
 N\ge\|(v,\xi)\|_\infty,\quad
 N^{-1}\le\min\{t-\tau,2\tau-t,\min_{1\le j\le p-d}|D_{jj}|\}.
\]
By \eqref{eq:band-conditions} and \eqref{eq:pivot-constraints},
\((v,t,\xi)\in K_N^\omega\). Hence
\begin{equation}\label{eq:compact-union}
K_N^\omega\subset K_{N+1}^\omega,\qquad
 x(E)\subset\bigcup_{\omega\in\mathcal S_k}\bigcup_{N\ge1}x(K_N^\omega).
\end{equation}

Fix \(\omega\in\mathcal S_k\). By \eqref{eq:band-rank} and
\eqref{eq:band-differential}, \(\operatorname{rank}D\mathcal E=\ell\)
and \(dF=G\,dx\) on \(Z\). For \(z\in K_N^\omega\), we have \(t>\tau\)
and \(\operatorname{sgn}D_{jj}=\omega_j\). Thus by \eqref{eq:inertia},
\[
 \#\{j:\sigma_j(G(z))>\tau\}
 \ge\#\{j:\sigma_j(G(z))>t\}
 =\#\{j:\omega_j=1\}\ge p-k.
\]
Together with \eqref{eq:pivot-constraints}, this proves \eqref{eq:general-bounds}.

For \(n=p+1+\ell\) and \(q=p-d\), the number of scalar inequalities
in \eqref{eq:pivot-constraints} is
\[
 s=2p+2q+2(p+\ell)+2+q=7p-3d+2\ell+2.
\]
Since \(\ell\le3dp\) and \(d\ge1\), we have \(\max\{n,q,\ell,s\}\le(6d+7)p\).
Applying Lemma~\ref{lem:general} to \(K_N^\omega\) with \(V=Z\),
\(C_0=6d+7\) and degree bound \(\max\{2m,3\}\), we obtain
\[
 L_\omega:=\sup_{N\ge1}\mathcal N_\delta(x(K_N^\omega))
 \le e^{C'p}(R/\delta)^k,
\]
where \(C'>0\) depends only on \(d\) and \(m\).

We claim that
\[
 \mathcal N_\delta\Bigl(\bigcup_{N\ge1}x(K_N^\omega)\Bigr)=L_\omega.
\]
This is clear if \(L_\omega=0\). Otherwise, put \(Q_\delta=[0,\delta]^p\).
If \(c+Q_\delta\) meets \(x(K_N^\omega)\subset[-R,R]^p\), then \(c\in[-R-\delta,R]^p\).
By \eqref{eq:cube-cover}, for each \(N\ge1\) we may therefore choose
\(c_{N,1},\ldots,c_{N,L_\omega}\in[-R-\delta,R]^p\), allowing repetitions, so that
\[
 x(K_N^\omega)\subset\bigcup_{j=1}^{L_\omega}(c_{N,j}+Q_\delta).
\]
Along a common subsequence \(N_i\to\infty\),
\(c_{N_i,j}\to c_j\) for all \(1\le j\le L_\omega\).
By \eqref{eq:compact-union}, each \(u\in\bigcup_{N\ge1}x(K_N^\omega)\)
belongs to \(x(K_{N_i}^\omega)\) for all large \(i\), so
\[
 \min_{1\le j\le L_\omega}\operatorname{dist}(u,c_j+Q_\delta)
 =\lim_{i\to\infty}\min_{1\le j\le L_\omega}
 \operatorname{dist}(u,c_{N_i,j}+Q_\delta)=0.
\]
Thus the closed cubes \(c_j+Q_\delta\) cover the union. The reverse bound follows by inclusion.

Consequently, by \eqref{eq:compact-union},
\[
 \mathcal N_\delta(x(E))
 \le\sum_{\omega\in\mathcal S_k} L_\omega
 \le 2^{p-d}e^{C'p}(R/\delta)^k
 \le e^{(C'+\log 2)p}(R/\delta)^k.
\]
Together with the case \(k=p\), this proves the lemma with
\(C_2=\max\{\log 3,C'+\log 2\}\).
\end{proof}

\begingroup
\raggedright
\bibliographystyle{amsplain}
\bibliography{references}
\endgroup
\end{document}